\documentclass[reqno,oneside,11pt,english]{amsart}
\usepackage{amsmath,amsfonts,amssymb,amsthm,mathtools}
\usepackage{ifthen,fancyhdr,cite,needspace}
\usepackage{xcolor}
\usepackage[pagebackref,colorlinks,citecolor=blue,linkcolor=blue,urlcolor=blue]{hyperref}
\hypersetup{
  pdftitle={Strong comparison principles for the homogeneous fractional p-Laplace equation and applications},
  pdfauthor={Jiang Li and Zhuang Wang}
}
\newtheorem{theorem}{Theorem}[section]
\newtheorem{lemma}[theorem]{Lemma}
\newtheorem{proposition}[theorem]{Proposition}
\newtheorem{corollary}[theorem]{Corollary}
\theoremstyle{definition}
\newtheorem{definition}[theorem]{Definition}
\newtheorem{remark}[theorem]{Remark}
\numberwithin{equation}{section}
\DeclareMathOperator{\supp}{supp}
\DeclareMathOperator{\dist}{dist}

\newcommand{\papername}{\scriptsize JIANG LI AND ZHUANG WANG}
\newcommand{\papertitle}{\scriptsize STRONG COMPARISON PRINCIPLES FOR THE HOMOGENEOUS FRACTIONAL $p$-LAPLACE EQUATION}
\fancypagestyle{plain}{%
  \fancyhf{}
  \fancyhead[C]{\ifthenelse{\isodd{\value{page}}}{\papername}{\papertitle}}
  \fancyfoot[C]{\thepage}
  }

\begin{document}
\title[Strong comparison principles for the homogeneous fractional $p$-Laplace equation]{Strong comparison principles for the homogeneous fractional $\boldsymbol{p}$-Laplace equation and applications}
\author{Jiang Li and Zhuang Wang$^{*}$}
\address[Jiang Li]{Key Laboratory of Computing and Stochastic Mathematics (Ministry of Education), School of Mathematics and Statistics, Hunan Normal University, Changsha, Hunan 410081, P.R. China.}
\email{jiang\_li@hunnu.edu.cn; jiangli.math@qq.com}
\address[Zhuang Wang]{Key Laboratory of Computing and Stochastic Mathematics (Ministry of Education), School of Mathematics and Statistics, Hunan Normal University, Changsha, Hunan 410081, P.R. China.}
\email{zwang@hunnu.edu.cn}
\thanks{\textsuperscript{*}Corresponding author: Zhuang Wang, zwang@hunnu.edu.cn.}
\date{}

\begin{abstract}
In this paper, we establish a strong comparison principle for fractional $p$-harmonic functions. More precisely, for $n\ge1$, $0<s<1$, $1<p<\infty$ and  a nonempty open set $\Omega\subset\mathbb R^n$,  let
\[
u,v\in W^{s,p}_{\mathrm{loc}}(\Omega)
\cap L_{sp}^{p-1}(\mathbb R^n),
\qquad u\le v\quad\text{a.e. in }\mathbb R^n,
\]
be fractional $p$-harmonic functions in $\Omega$.
We prove that if $u(x_0)=v(x_0)$ at some $x_0\in\Omega$, then
 $u=v$ almost everywhere in $\mathbb R^n$
and pointwise  in $\Omega$. {Furthermore, we present three applications of our comparison principles.
First, we give a necessary and sufficient condition for finite maxima of
fractional \(p\)-harmonic functions to remain fractional \(p\)-harmonic.
Second, we establish a maximum principle for the gradients of  fractional $p$-harmonic functions.
Third, we establish an affine rigidity result for  Lipschitz fractional
\(p\)-harmonic functions attaining
their Lipschitz constant at two distinct points, with at least one of the
points lying in \(\Omega\).}
%
\end{abstract}
\date{\today}
\maketitle
\vspace{-0.90cm}
\tableofcontents
\section{Introduction}\label{sec:introduction}
\begingroup
The strong comparison principle is a fundamental rigidity
result in the study of elliptic partial differential
equations, including fully nonlinear degenerate elliptic
equations (cf.~\cite{LiWang2018,LiNguyenWang2020}).
It asserts that if two ordered weak solutions $u$ and $v$
in a domain $\Omega$ satisfy $u(x_0)=v(x_0)$ for some
$x_0\in\Omega$, then $u\equiv v$ in $\Omega$, where the
ordering $u\leq v$ is imposed in $\Omega$ for local equations
and typically in $\mathbb R^n$ for nonlocal equations.
In combination with moving-plane, sliding, and polarization
methods, it plays an important role in the study of
symmetry of solutions
\cite{Damascelli1998,DamascelliPacella1998,ChenLi2018,DaiLiuWang2022,ref01,ref16},
monotonicity of solutions
\cite{Damascelli1998,DamascelliPacella1998,ChenHu2021,DaiLiuWang2022,ref13,ref01,ref16,Liu2021,WangLiu2024},
and the strict monotonicity of eigenvalues with respect to
domain perturbations
\cite{AnoopKumar2023,KumarBiswas2024}.

For the classical $p$-Laplace equation
\[
-\operatorname{div}(|\nabla u|^{p-2}\nabla u)=0
\qquad\text{in }\Omega,\quad 1<p<\infty,
\]
a function $u\in W^{1,p}_{\mathrm{loc}}(\Omega)$ is called a \emph{$p$-harmonic function} in $\Omega$ if it satisfies the equation
in the distributional sense. If $n=1$, every $p$-harmonic function on an interval is affine, since $(|u'|^{p-2}u')'=0$ in the distributional sense. Hence the strong comparison principle holds on intervals. For $n=2$, the strong comparison principle for $p$-harmonic functions was established by Manfredi~\cite[Theorem~2]{Manfredi1988}. In the linear case  $p=2$, the strong comparison principle holds in every dimension, since the difference of two harmonic functions is harmonic and the conclusion follows from the strong maximum or minimum principle. However, for $n\ge3$ and $p\ne2$, the strong comparison principle for $p$-harmonic functions remains an open problem; see~\cite{BjornBjornErikssonBiqueZhou2026,Lindqvist2019}. 

The fractional $p$-Laplace equation, as a nonlocal counterpart of the classical $p$-Laplace equation, also gives rise to the problem of strong comparison. 
Let $n\ge1$, $0<s<1$ and $1<p<\infty$, and let $\Omega\subset\mathbb R^n$ be a nonempty open set. The fractional $p$-Laplacian is defined pointwise by
\[
(-\Delta_p)^s u(x):=2\lim_{\varepsilon\to0^+}
\int_{\mathbb R^n\setminus B(x,\varepsilon)}
\frac{|u(x)-u(y)|^{p-2}(u(x)-u(y))}{|x-y|^{n+sp}}\,dy,
\]
whenever the limit exists and is finite. In this paper, we focus on \emph{weak solutions} of the homogeneous fractional $p$-Laplace equation
\begin{equation}\label{eq:operator}
(-\Delta_p)^s u=0\qquad\text{in }\Omega.
\end{equation}
A function $u\in W^{s,p}_{\mathrm{loc}}(\Omega)
\cap L_{sp}^{p-1}(\mathbb R^n)$ is called a weak solution
of \eqref{eq:operator} if it satisfies the equation
in the distributional sense.
{Here, $W^{s,p}_{\mathrm{loc}}(\Omega)$ denotes the local
fractional Sobolev space, and $L_{sp}^{p-1}(\mathbb R^n)$
denotes the tail space associated with the fractional
$p$-Laplacian.
We refer to Section~\ref{sec:preliminaries} for the precise
definitions of these spaces and weak solutions,
and to~\cite{KorvenpaaKuusiLindgren2019} for the relations
between different notions of solutions.}
{Such a function is also called a \emph{fractional
$p$-harmonic function} in $\Omega$. It is well known that fractional $p$-harmonic functions
are locally H\"older continuous in $\Omega$;
see Lemma~\ref{s2:regularity}.}
In contrast to the one-dimensional $p$-harmonic functions,
fractional $p$-harmonic functions on intervals need not
be affine. For example, for every $0<s<1$ and
$1<p<\infty$, the function $u(x)=(x^+)^s$ is a fractional
$p$-harmonic function in $(0,\infty)$;
see~\cite[Lemma~3.1]{IannizzottoMosconiSquassina2016}.

Several strong comparison principles for  fractional $p$-harmonic functions $u,v$ in $\Omega$ have been established in the literature under various regularity assumptions on $u,v$ and certain relations between $s$ and $p$. For $n\ge1$, Jarohs~\cite[Theorem~1.1]{ref13} established such a principle for $u,v\in\widetilde W^{s,p}(\Omega)$ with either $1/(1-s)<p\le2$ and one of $u,v$ belonging to $L^\infty(\mathbb R^n)$, or $p\ge2$ and one of $u,v$ belonging to $L^\infty(\mathbb R^n)\cap C^{0, \alpha}_{\mathrm{loc}}(\Omega)$ for some $\alpha\in(0,1]$ satisfying $\alpha(p-2)>sp-1$. Here,  the space $\widetilde W^{s,p}(\Omega)$ is defined by
\[
\widetilde W^{s,p}(\Omega):=\left\{h\in L^p_{\mathrm{loc}}(\mathbb R^n):
\int_\Omega\int_{\mathbb R^n}\frac{|h(x)-h(y)|^p}{|x-y|^{n+sp}}\,dy\,dx<\infty\right\}.
\]
Colasuonno--Ferrari--Gervasio--Quarteroni~\cite[Theorem~2.1]{ColasuonnoFerrariGervasioQuarteroni2023} also established a strong comparison principle for $u,v\in\widetilde W^{s,p}(\Omega)\cap C(\Omega)$ on bounded domains in dimensions $n\ge1$, under the additional assumption that the difference of the nonlinear fluxes associated with $u$ and $v$ is integrable over $\Omega\times\Omega$ with respect to the measure $|x-y|^{-n-sp}\,dx\,dy$.
This condition may fail even for bounded smooth functions when $sp\ge p-1$. In the superquadratic case $p>2$ and in dimensions $n\ge2$, the strong comparison principle was established by Biswas--Roy--Sen~\cite[Theorems~3.1 and~3.8]{ref01} for either $sp<p-1$ with $u,v\in C^{sp/(p-1)+\varepsilon}_{\mathrm{loc}}(\Omega)$ for some $\varepsilon>0$, or $sp>p-2$ with $u,v\in C^{0,1}_{\mathrm{loc}}(\Omega)$, $u\in C^1(\Omega)$, and $\{\nabla u=0\}\Subset\Omega$.

Strong comparison principles have also been established
for positive weak solutions of fractional $p$-Laplacian
and fractional $(p,q)$-Laplacian equations with reaction
terms under various Dirichlet or exterior conditions;
see~\cite{GiacomoniKumarSreenadh2021,
GiacomoniKumarSreenadh2022,
IannizzottoMosconiPapageorgiou2023
}.
Other strong comparison and related rigidity principles
concern a function and its own reflection
(see \cite{ref01} for $n\ge2$ and
\cite{ChenLi2018,ref16} for $n\ge1$),
or its translations (see \cite{WuChen2020}).

{Our aim here is to establish strong comparison principles for fractional $p$-harmonic functions, in the full  range $n\geq 1$, $0<s<1$ and $1<p<\infty$, without  additional assumptions on the regularity of the solutions.} 

We now state the main comparison principle.
\begin{theorem}\label{cor:homogeneous-solutions}
Let $n\ge1$, $0<s<1$ and $1<p<\infty$, and let $\Omega\subset\mathbb R^n$ be a nonempty open set. Suppose
\[
u,v\in W_{\mathrm{loc}}^{s,p}(\Omega)\cap L_{sp}^{p-1}(\mathbb R^n),
\qquad u\le v\quad\text{a.e. in }\mathbb R^n,
\]
and both $u$ and $v$ are fractional $p$-harmonic functions in $\Omega$.
If $u(x_0)=v(x_0)$ at one point $x_0\in\Omega$, then $u=v$ almost everywhere in $\mathbb R^n$, and pointwise in $\Omega$.
\end{theorem}

{Under the assumptions of Theorem~\ref{cor:homogeneous-solutions},
its conclusion can be equivalently formulated as follows:
either $u(x)<v(x)$ for every $x\in\Omega$, or $u=v$
almost everywhere in $\mathbb R^n$ and pointwise in $\Omega$.}
To prove Theorem~\ref{cor:homogeneous-solutions}, we need
the following proposition, which can be regarded as an
almost-everywhere version of the strong comparison principle. {For the notion $(-\Delta_p)^s u\leq(-\Delta_p)^s v$ weakly in $\Omega$, we refer to Definition~\ref{def:joint-order}.}
\begin{proposition}\label{thm:general-weak}
Let $n\ge1$, $0<s<1$ and $1<p<\infty$, and let $\Omega\subset\mathbb R^n$ be a nonempty open set. Let $u,v$ be finite almost everywhere in $\mathbb R^n$,
with
\begin{equation}\label{eq:general-profiles}
u,v\in W^{s,p}_{\mathrm{loc}}(\Omega),\qquad
u\le v\quad\text{a.e. in }\mathbb R^n.
\end{equation}
Assume that $u$ and $v$
 satisfy
\begin{equation}\label{eq:general-weak-order}
(-\Delta_p)^s u\le(-\Delta_p)^s v
\qquad\text{weakly in }\Omega.
\end{equation}
Then either
\begin{equation}\label{eq:general-weak-alternative}
u=v\quad\text{a.e. in }\mathbb R^n,
\qquad\text{or}\qquad
u<v\quad\text{a.e. in }\Omega.
\end{equation}
\end{proposition}

Theorem~\ref{cor:homogeneous-solutions} establishes the strong
comparison principle for two fractional $p$-harmonic functions.
Since every fractional $p$-harmonic function is both a weak
subsolution and a weak supersolution of the homogeneous
fractional $p$-Laplace equation \eqref{eq:operator}, it is natural to consider
the strong comparison principle between a weak subsolution and a weak supersolution.
We have the following result for continuous weak subsolutions
and supersolutions.

\begin{theorem}\label{thm:main}
Let $n\ge1$, $0<s<1$ and $1<p<\infty$, and let $\Omega\subset\mathbb R^n$ be a nonempty open set. Suppose
\begin{equation}\label{eq:profiles}
u,v\in C(\Omega)\cap W_{\mathrm{loc}}^{s,p}(\Omega)
\cap L_{sp}^{p-1}(\mathbb R^n),\qquad
u\le v\quad\text{a.e.\ in }\mathbb R^n,
\end{equation}
and that $u$ and $v$ are a weak subsolution and a weak supersolution of the homogeneous fractional $p$-Laplace equation \eqref{eq:operator}, respectively.
If $u(x_0)=v(x_0)$ at one point $x_0\in\Omega$, then $u=v$ almost everywhere in $\mathbb R^n$, and pointwise in $\Omega$.
\end{theorem}

{The strong comparison principles are closely related to the strong minimum and maximum principles. In particular,} taking one of the comparison functions in Theorem~\ref{thm:main} to be identically zero, we obtain the following strong minimum and maximum principles.

\begin{corollary}\label{cor:strong-extrema}
Let $n\ge1$, $0<s<1$ and $1<p<\infty$, and let $\Omega\subset\mathbb R^n$ be a nonempty open set. Let
\[
u\in C(\Omega)\cap W_{\mathrm{loc}}^{s,p}(\Omega)
\cap L_{sp}^{p-1}(\mathbb R^n).
\]
Then the following strong extremum principles hold.
\begin{enumerate}
\item[\rm(i)] \emph{Strong minimum principle.}
Suppose that $u\ge0$ almost everywhere in $\mathbb R^n$
and that $u$ is a weak supersolution of the homogeneous
fractional $p$-Laplace equation in $\Omega$.
If $u(x_0)=0$ at one point $x_0\in\Omega$, then $u=0$
almost everywhere in $\mathbb R^n$, and pointwise in $\Omega$.

\item[\rm(ii)] \emph{Strong maximum principle.}
Suppose that $u\le0$ almost everywhere in $\mathbb R^n$
and that $u$ is a weak subsolution of the homogeneous
fractional $p$-Laplace equation in $\Omega$.
If $u(x_0)=0$ at one point $x_0\in\Omega$, then $u=0$
almost everywhere in $\mathbb R^n$, and pointwise in $\Omega$.
\end{enumerate}
\end{corollary}

For the homogeneous fractional $p$-Laplace equation,
in the pointwise setting, Chen--Li~\cite[Theorem~2.1]{ChenLi2018}
established a strong minimum principle for functions
$u\in C^{1,1}_{\mathrm{loc}}(\Omega)
\cap L_{sp}^{p-1}(\mathbb R^n)$ satisfying
$(-\Delta_p)^s u\ge0$ pointwise in $\Omega$.
In the weak setting, a strong minimum principle for weak
supersolutions
$u\in C(\overline\Omega)\cap W^{s,p}_{\mathrm{loc}}(\Omega)
\cap L^p_{\mathrm{loc}}(\mathbb R^n)
\cap L_{sp}^{p-1}(\mathbb R^n)$
was established by
Del Pezzo--Quaas~\cite[Theorem~1.4]{ref06}. {Applying either of these minimum principles to $-u$ gives  the analogous strong maximum principle. 
Corollary~\ref{cor:strong-extrema} extends the strong
minimum (and maximum) principles of \cite{ChenLi2018,ref06} for the homogeneous
fractional $p$-Laplace equation to continuous weak
super- and subsolutions, respectively.}

The minimum of two weak supersolutions of
the classical $p$-Laplace equation
(see~\cite[Theorem~3.23]{HeinonenKilpelainenMartio2006})
or the homogeneous fractional $p$-Laplace equation
(see~\cite[Theorem~1.1]{KorvenpaaKuusiPalatucci2016})
is again a weak supersolution.
By changing signs, the corresponding result holds for
the maximum of two weak subsolutions.
However, the maximum of two $p$-harmonic functions need
not be $p$-harmonic, as illustrated by the fact that
$\max\{x_n,-x_n\}=|x_n|$ is not $p$-harmonic in
$(-1,1)^n$; see~\cite[Example~3.3]{BjornBjornShanmugalingam2021}.
The same phenomenon occurs in the fractional setting.
Indeed, by~\cite[Lemmas~3.1 and~3.2]{IannizzottoMosconiSquassina2016},
both $(x_n^+)^s$ and the constant function $1$ are
fractional $p$-harmonic in the upper half-space, whereas
their maximum is not fractional $p$-harmonic there.
This leads to the question of when the maximum of finitely
many fractional $p$-harmonic functions is again fractional
$p$-harmonic. {As the first application of our strong comparison principles,
we provide a complete answer to this question in the more
general setting of the nonhomogeneous fractional
$p$-Laplace equation.}

\begin{theorem}\label{thm:finite-maxima}
Let $n\ge1$, $0<s<1$, $1<p<\infty$ and $m\ge2$. Let $\Omega\subset\mathbb R^n$ be a nonempty open set and let
$f\in {L^1_{\mathrm{loc}}(\Omega)}$. Suppose 
\[
u_1,\ldots,u_m\in W^{s,p}_{\mathrm{loc}}(\Omega)
\cap L^{p-1}_{sp}(\mathbb R^n)
\]
are weak solutions of $(-\Delta_p)^s h=f$ in $\Omega$.
Let
\begin{equation}\label{eq:finite-maximum}
U(x)=\max\{u_1(x),\ldots,u_m(x)\}.
\end{equation}
Then the following are equivalent:
\begin{enumerate}
\item[\rm(i)] $U$ is a weak solution of $(-\Delta_p)^s U=f$
in $\Omega$.
\item[\rm(ii)] There exists a nonempty open set $\Omega_0\subset \Omega$
in which $U$ is a weak solution of $(-\Delta_p)^s U=f$.
\item[\rm(iii)] There is an index $j_0$ such that
\begin{equation}\label{eq:dominating-member}
U= u_{j_0}\quad\text{a.e. in }\mathbb R^n.
\end{equation}
\end{enumerate}
\end{theorem}

The homogeneous case of Theorem~\ref{thm:finite-maxima}
is of particular interest. When only two fractional
$p$-harmonic functions are involved, the characterization
can be expressed simply in terms of the ordering of
the two functions on $\mathbb R^n$. Thus, we obtain
the following corollary.

\begin{corollary}\label{cor:two-maxima}
Let $n\ge1$, $0<s<1$ and $1<p<\infty$, and let $\Omega\subset\mathbb R^n$ be a nonempty open set. Let
$u,v\in W^{s,p}_{\mathrm{loc}}(\Omega)\cap L^{p-1}_{sp}(\mathbb R^n)$
be fractional $p$-harmonic functions in $\Omega$. Then
$\max\{u,v\}$ is a fractional $p$-harmonic function in some nonempty open
subset of $\Omega$ if and only if
\begin{equation}\label{eq:two-functions}
u\le v\quad\text{a.e. in }\mathbb R^n
\qquad\text{or}\qquad
v\le u\quad\text{a.e. in }\mathbb R^n.
\end{equation}
\end{corollary}


As the second application of our strong comparison principles,
we establish the following maximum principle for the gradients
of fractional $p$-harmonic functions. While the maximum
principle for the gradients of $p$-harmonic functions is well
known (cf.~\cite[Corollary~4.2]{MaricondaTreu2002}) and,
more generally, holds for a class of quasilinear elliptic
equations (cf.~\cite[Theorem~15.1]{GilbargTrudinger2001}),
the analogous statement for fractional $p$-harmonic functions
appears to be new; to the best of our knowledge, it has not
been established previously in the full range
$1<p<\infty$ and $0<s<1$.

\begin{theorem}
\label{thm:gradient-max-scp}
Let $n\ge1$, $0<s<1$ and $1<p<\infty$, and let $\Omega\subset\mathbb R^n$ be a nonempty bounded open set. Suppose that
\[
 u\in C^1(\mathbb R^n)\cap L^\infty(\mathbb R^n),
 \qquad
 L:=\|\nabla u\|_{L^\infty(\mathbb R^n)}<\infty,
\]
and that $u$ is a fractional $p$-harmonic function in $\Omega$.
Then, for every $e\in\mathbb S^{n-1}$,
\begin{equation}\label{eq:app-directional-max}
 \sup_{x\in\Omega}\partial_eu(x)
 \le \sup_{x\in\mathbb R^n\setminus\Omega}\partial_eu(x).
\end{equation}
Consequently,
\begin{equation}\label{eq:app-gradient-max}
 \sup_{x\in\Omega}|\nabla u(x)|
 \le \sup_{x\in\mathbb R^n\setminus\Omega}|\nabla u(x)|,
\end{equation}
\end{theorem}

In addition to the maximum principle for the gradient,
the strong comparison principle also provides information
about the equality case in the Lipschitz inequality
\[
|u(x)-u(y)|\leq \operatorname{Lip}(u)|x-y|.
\]
We are particularly interested in the affine rigidity of
fractional $p$-harmonic functions for which equality
holds at two distinct points.
Finally, as the third application of our comparison principle, we establish
the following affine rigidity result for  Lipschitz fractional $p$-harmonic functions.

\begin{theorem}
\label{thm:extremal-secant-scp}
Let $n\ge1$, $0<s<1$ and $1<p<\infty$, and let $\Omega\subset\mathbb R^n$ be a nonempty open set. {Suppose that $u\in L_{sp}^{p-1}(\mathbb R^n)$ is  Lipschitz on $\mathbb R^n$ and is a fractional $p$-harmonic function in $\Omega$.
Denote its Lipschitz constant by}
\[
 L:=\operatorname{Lip}(u)
   =\sup_{x\ne y}\frac{|u(x)-u(y)|}{|x-y|}.
\]
If there exist $x_0\in\Omega$ and $y_0\in\mathbb R^n\setminus\{x_0\}$
such that
\begin{equation}\label{eq:app-secant-equality}
 |u(y_0)-u(x_0)|=L|y_0-x_0|,
\end{equation}
then $u$ is an affine function, that is, there are $a\in\mathbb R^n$ and $b\in\mathbb R$ such that
\begin{equation}\label{eq:app-affine-conclusion}
 u(x)=a\cdot x+b\quad\text{for every }x\in\mathbb R^n,
 \qquad |a|=L.
\end{equation}
In particular, if $sp\le p-1$, then $a=0$ and $u$ is constant.
\end{theorem}

{Zhang~\cite[Lemma~2.3]{Zhang2026Gradient} established the corresponding affine rigidity result in the global case $\Omega=\mathbb R^n$, under the assumptions $n\geq2$, $1<p<2$ and $sp>p-1$, and used it to deduce the interior $C^{1,\alpha}$ regularity of fractional $p$-harmonic functions via a Liouville theorem (see~\cite[Theorem~4.11]{Zhang2026Gradient}). Theorem~\ref{thm:extremal-secant-scp} extends this affine rigidity  result to arbitrary nonempty open sets and to the full range $n\geq1$, $0<s<1$ and $1<p<\infty$, including the regime $sp\leq p-1$ where $u$ must be constant.}

\textbf{Organization of the paper.}
In Section~\ref{sec:preliminaries}, we introduce the notation
and function spaces used in this paper, recall some basic
regularity results for fractional $p$-harmonic functions,
and establish several auxiliary lemmas. In particular, two explicit classes of test functions are constructed in Lemmas~\ref{s2:inverse-tests} and~\ref{s22:lem-for-1.2}.
In Section~\ref{sec:general-weak}, we give the proof of
Proposition~\ref{thm:general-weak}.
In Section~\ref{sec:remote}, we establish the strong comparison
principle for fractional $p$-harmonic functions and prove
Theorem~\ref{cor:homogeneous-solutions}.
In Section~\ref{s5:section}, we prove Theorem~\ref{thm:main},  the strong comparison
principle for continuous weak subsolutions and supersolutions.
Finally,  Section~\ref{sec:applications} presents the three applications of our comparison principles and proves Theorems~\ref{thm:finite-maxima}, \ref{thm:gradient-max-scp} and~\ref{thm:extremal-secant-scp}. 

\section{Preliminaries}\label{sec:preliminaries}

\subsection{Notation and conventions}
Unless specified otherwise, $\Omega\subset\mathbb R^n$ is a
nonempty open set. All measures and integrals below are with
respect to Lebesgue measure; $|E|$ denotes the measure of a
measurable set $E$.
For $x=(x_1,\ldots,x_n)\in\mathbb R^n$, we denote its
Euclidean norm by $|x|:=(\sum_{i=1}^{n}x_i^2)^{1/2}$.
For $A\subset\mathbb R^n$, the complement of $A$
in $\mathbb R^n$, its closure, and its boundary are denoted
by $A^c:=\mathbb R^n\setminus A$, $\overline A$, and
$\partial A$, respectively. For $x\in\mathbb R^n$ and $A,B\subset\mathbb R^n$,
the distance from $x$ to $A$, the distance between $A$
and $B$, and the diameter of $A$ are denoted by
$\operatorname{dist}(x,A)$, $\operatorname{dist}(A,B)$,
and $\operatorname{diam}A$, respectively, where
\[
\begin{gathered}
\operatorname{dist}(x,A):=\inf_{y\in A}|x-y|,\qquad
\operatorname{dist}(A,B):=\inf_{x\in A,\,y\in B}|x-y|,\\
\operatorname{diam}A:=\sup_{x,y\in A}|x-y|.
\end{gathered}
\]
The notation $V\Subset\Omega$ means that $\overline V$ is
compact and contained in $\Omega$.
For $x_0\in\mathbb R^n$ and $r>0$, let
$B_r(x_0):=\{x:|x-x_0|<r\}$.
We denote the unit sphere by
$\mathbb S^{n-1}:=\{e\in\mathbb R^n:|e|=1\}$.
The symbol $\mathbf1_E$ is the characteristic function of $E$.

For $t\in\mathbb R$, let
\[
 t^+:=\max\{t,0\},\qquad
 t^-:=\max\{-t,0\},\qquad
 \operatorname{sgn}(t):=
 \begin{cases}1,&t>0,\\0,&t=0,\\-1,&t<0.\end{cases}
\]
Constants are positive and denoted by $C$; we write
$C=C_{a,b,\ldots}$ to signify that the constant depends
only on the parameters $a,b,\ldots$.

\subsection{Function spaces and weak solutions}

For $1\le p<\infty$, let the Lebesgue space
\[
L^p(\Omega):=\left\{u:\Omega\to\mathbb R\text{ measurable}:
\int_\Omega |u(x)|^p\,dx<\infty\right\}
\]
be endowed with the norm
\[
\|u\|_{L^p(\Omega)}:=
\left(\int_\Omega|u(x)|^p\,dx\right)^{1/p}.
\]
The space of essentially bounded measurable functions is defined by
\[
L^\infty(\Omega):=\left\{u:\Omega\to\mathbb R\text{ measurable}:
\operatorname*{ess\,sup}_{x\in\Omega}|u(x)|<\infty\right\},
\]
with the norm
\[
\|u\|_{L^\infty(\Omega)}:=
\operatorname*{ess\,sup}_{x\in\Omega}|u(x)|.
\]
For a function $\phi\in L^\infty(\mathbb R^n)$, we simply write $\|\phi\|_{\infty}=\|\phi\|_{L^{\infty}(\mathbb R^n)}$.
The local $L^p$ space is defined by
\[
L^p_{\mathrm{loc}}(\Omega):=
\left\{u:\Omega\to\mathbb R\text{ measurable}:
 u\in L^p(K)\ \text{for every compact }K\subset\Omega\right\}.
\]

We write $C(\Omega)$ for the continuous functions
on $\Omega$, $C^1(\Omega)$ for the continuously differentiable
functions, and $C_c^\infty(\Omega)$ for the smooth functions
with compact support in $\Omega$. For $u\in C^1(\Omega)$, we denote the gradient of $u$ by $\nabla u$ and its directional
derivative along a unit vector $e$ by
$\partial_eu:=e\cdot\nabla u$.

For $0<\gamma<1$, the  H\"older space is defined by
\[
C^{0,\gamma}(\Omega):=
\{u\in C(\Omega):\|u\|_{C^{0,\gamma}(\Omega)}<\infty\},
\]
endowed with the norm
\[
\|u\|_{C^{0,\gamma}(\Omega)}:=
\|u\|_{L^\infty(\Omega)}+
\sup_{\substack{x,y\in\Omega\\x\ne y}}
\frac{|u(x)-u(y)|}{|x-y|^\gamma}.
\]
The Lipschitz space is defined by
\[
C^{0,1}(\Omega):=
\{u\in C(\Omega):\|u\|_{C^{0,1}(\Omega)}<\infty\},
\]
with the norm
\[
\|u\|_{C^{0,1}(\Omega)}:=
\|u\|_{L^\infty(\Omega)}+\operatorname{Lip}(u;\Omega),
\qquad
\operatorname{Lip}(u;\Omega):=
\sup_{\substack{x,y\in\Omega\\x\ne y}}
\frac{|u(x)-u(y)|}{|x-y|}.
\]
The local H\"older space is defined by
\[
C^{0,\gamma}_{\mathrm{loc}}(\Omega):=
\{u\in C(\Omega):u\in C^{0,\gamma}(V)
\text{ for every open }V\Subset\Omega\}.
\]

For $s\in (0, 1)$, $1<p<\infty$, and a measurable function $u$ on an open set $\Omega\subset \mathbb R^n$,  the Gagliardo seminorm of $u$ is denoted by
\[
[u]_{W^{s, p}(\Omega)}:=\left(\int_{\Omega}\int_{\Omega}
\frac{|u(x)-u(y)|^p}{|x-y|^{n+sp}}\,dy\,dx\right)^{1/p}.
\]
Let the fractional Sobolev space (see~\cite[Section~2]{DiNezzaPalatucciValdinoci2012}) 
$$W^{s, p}(\Omega):=\left\{u\in L^p(\Omega): [u]_{W^{s, p}(\Omega)}<\infty\right\}$$  
be endowed with the norm
$$\|u\|_{W^{s, p}(\Omega)}:= \|u\|_{L^p(\Omega)}+[u]_{W^{s, p}(\Omega)}.$$
The local fractional Sobolev space is defined by
$$W_{\rm loc}^{s, p}(\Omega):=\left\{u\in L_{\rm loc}^1(\mathbb R^n): u\in W^{s, p}(\Omega') \text{ for all } \Omega'\Subset\Omega\right\}$$
We use the natural tail space
\[
L_{sp}^{p-1}(\mathbb R^n)
:=\left\{u\in L^1_{\rm loc}(\mathbb R^n):\int_{\mathbb R^n}
\frac{|u(y)|^{p-1}}{(1+|y|)^{n+sp}}\,dy<\infty\right\}.
\]
It is clear that $L^\infty(\mathbb R^n)\subset L_{sp}^{p-1}(\mathbb R^n)$, since $1/(1+|y|)^{n+sp}$ is integrable in $\mathbb R^n$. Moreover, given $u, v\in W^{s, p}(\Omega)\cap L_{sp}^{p-1}(\mathbb R^n)$, a direct computation shows that both $u-v$ and $(u-v)^+$ belong to $W^{s, p}(\Omega)\cap L_{sp}^{p-1}(\mathbb R^n)$.

Let $\Omega_1\Subset\Omega_2\subset\mathbb R^n$ be two open and bounded sets, and let $g\in L_{sp}^{p-1}(\mathbb R^n)$. Define
\begin{equation*}\label{s2:zero-space}
	X^{s,p}_{g}(\Omega_1,\Omega_2)
	=\big\{\phi\in W^{s,p}(\Omega_2)\cap L_{sp}^{p-1}(\mathbb R^n):
	\phi=g\text{ a.e. on }\mathbb R^n\setminus\Omega_1\big\}.
\end{equation*}
If $g$ is identically zero, we simply write $X^{s,p}_{0}(\Omega_1,\Omega_2)$.  It is clear that $C_0^{\infty}(\Omega_1)\subset X^{s,p}_{0}(\Omega_1,\Omega_2)$.  By \cite[Lemma 2.11]{ref03}, we also have
\begin{equation}\label{eq:embedding}
	X^{s,p}_{0}(\Omega_1,\Omega_2)\subset W^{s, p}(\mathbb R^n).
\end{equation} We refer to \cite{ref03} for more details on the space $X^{s,p}_{g}(\Omega_1,\Omega_2)$.

For a measurable function $u:\mathbb R^n\to\mathbb R$, we denote its
nonlinear flux by
\[
J_u(x,y):=|u(x)-u(y)|^{p-2}\bigl(u(x)-u(y)\bigr),
\qquad\text{for a.e. }(x,y)\in\mathbb R^n\times\mathbb R^n.
\]
\begin{definition}\label{s2:weak-formulation}
Let $n\ge1$, $0<s<1$ and $1<p<\infty$. Let $f\in {L^1_{\operatorname{loc}}(\Omega)}$ and let
\[
u\in W^{s,p}_{\operatorname{loc}}(\Omega)
\cap L_{sp}^{p-1}(\mathbb R^n).
\]
We say that $u$ is a \emph{weak subsolution} of
$(-\Delta_p)^s u=f$ in $\Omega$ if, for every
nonnegative test function $\phi\in C_c^\infty(\Omega)$,
\begin{equation}\label{s2:energy-weak}
\int_{\mathbb R^n}\int_{\mathbb R^n}
\frac{
J_u(x,y)
(\phi(x)-\phi(y))
}{
|x-y|^{n+sp}
}\,dy\,dx
\le \int_\Omega f\phi\,dx.
\end{equation}
Similarly, $u$ is called a \emph{weak supersolution}
of $(-\Delta_p)^s u=f$ in $\Omega$ if the reverse
inequality in \eqref{s2:energy-weak} holds for every
nonnegative test function $\phi\in C_c^\infty(\Omega)$. Moreover, $u$ is called a \emph{weak solution} of
$(-\Delta_p)^s u=f$ in $\Omega$ if equality in
\eqref{s2:energy-weak}   holds for every 
$\phi\in C_c^\infty(\Omega)$.
\end{definition}

\begin{remark}\label{s2:individual-compact-tests}
	If $f\in L^\infty_{\mathrm{loc}}(\Omega)$, then the inequality
	\eqref{s2:energy-weak} (resp.\ its reverse inequality) in
	Definition~\ref{s2:weak-formulation} holds for every nonnegative
	$\phi\in W^{s,p}(\mathbb R^n)$ with $\operatorname{supp}\phi\Subset\Omega$;
	see, e.g.,~\cite[Definition~2.1 and Remark~2.2]{BianchiBrascoSkZagati2024}
	and~\cite[Definition~1.1]{DieningKimLeeNowak2025}.
\end{remark}

Under the assumptions {on} $u$ and the test functions in Definition~\ref{s2:weak-formulation}, we have
\begin{equation}\label{L1-single}
	\frac{J_u(x,y)\bigl(\phi(x)-\phi(y)\bigr)}{|x-y|^{n+sp}} \in L^1(\mathbb R^n\times\mathbb R^n),
	\end{equation}
and hence Definition~\ref{s2:weak-formulation} is well-defined; see \cite[Remark 2.2]{BianchiBrascoSkZagati2024}.

\begin{definition}\label{def:joint-order}
Let $n\ge1$, $0<s<1$ and $1<p<\infty$, and let \(u, v \in W^{s,p}_{\mathrm{loc}}(\Omega)\). We write \((-\Delta_p)^s u \le (-\Delta_p)^s v\) weakly in \(\Omega\) if for every nonnegative test function \(\phi \in C_c^\infty(\Omega)\), the integrand
\begin{equation}\label{L1-integral}
\frac{\bigl(J_v(x,y)-J_u(x,y)\bigr)\bigl(\phi(x)-\phi(y)\bigr)}{|x-y|^{n+sp}} \in L^1(\mathbb R^n\times\mathbb R^n)
\end{equation}
and its Lebesgue integral is nonnegative, i.e., 
\begin{equation}\label{eq:joint-flux}
	\int_{\mathbb R^n}\int_{\mathbb R^n}
	\frac{\bigl(J_v(x,y)-J_u(x,y)\bigr)\bigl(\phi(x)-\phi(y)\bigr)}{|x-y|^{n+sp}}\,dy\,dx \ge 0.
\end{equation}
\end{definition}

{
	Unlike Definition~\ref{s2:weak-formulation}, which concerns a single function with natural tail integrability, Definition~\ref{def:joint-order} does not require \(u\) and \(v\) to belong to \(L_{sp}^{p-1}(\mathbb R^n)\). 
	As a consequence, the individual integrability condition \eqref{L1-single} for \(u\) or \(v\) may fail to hold. Instead, Definition~\ref{def:joint-order} directly requires the joint integrability condition \eqref{L1-integral}. 
	It is clear that if \eqref{L1-single} holds for both \(u\) and \(v\), then \eqref{L1-integral} follows. 
	However, Definition~\ref{def:joint-order} does not require \eqref{L1-single} to hold for either \(u\) or \(v\), nor does it impose separate sub- and supersolution inequalities.
}

\begin{remark}\label{s2:sub-super-}
	Let $u$ be a weak subsolution and $v$ be a weak supersolution of $(-\Delta_p)^s h=f$ in $\Omega$ as in Definition~\ref{s2:weak-formulation}. Then  \eqref{L1-single} holds for both \(u\) and \(v\), and hence \eqref{L1-integral} follows. Moreover, since $u$ satisfies the inequality \eqref{s2:energy-weak} and $v$ satisfies the reverse, we obtain \eqref{eq:joint-flux}. Consequently, we have \((-\Delta_p)^s u \le (-\Delta_p)^s v\) weakly in \(\Omega\) in the sense of Definition~\ref{def:joint-order}. 
\end{remark}

\subsection{Admissible test functions}

As observed in Remark~\ref{s2:individual-compact-tests},
if $f\in L^\infty_{\mathrm{loc}}(\Omega)$, the class of
admissible test functions in
Definition~\ref{s2:weak-formulation} can be extended from
nonnegative functions in $C_c^\infty(\Omega)$ to
nonnegative functions $\phi\in W^{s,p}(\mathbb R^n)$
with $\operatorname{supp}\phi\Subset\Omega$.
For the weak formulation in
Definition~\ref{def:joint-order}, we establish a
corresponding result for bounded test functions in
the following lemma.

\begin{lemma}
\label{s2:compact-tests}
Let $n\ge1$, $0<s<1$ and $1<p<\infty$, and let $u,v\in W^{s,p}_{\mathrm{loc}}(\Omega)$ satisfy \((-\Delta_p)^s u \le (-\Delta_p)^s v\) weakly in \(\Omega\) in the sense of Definition~\ref{def:joint-order}. Then \eqref{L1-integral} and
\eqref{eq:joint-flux} remain valid for every bounded nonnegative function
$\phi\in W^{s,p}(\mathbb R^n)$ with $\operatorname{supp}\phi\Subset\Omega$.
\end{lemma}

\begin{proof}
Given a bounded nonnegative function
$\phi\in W^{s,p}(\mathbb R^n)$ with $\operatorname{supp}\phi\Subset\Omega$, choose bounded open sets $K$, $V$ and $V'$ such that
\[
 \operatorname{supp}\phi\subset K,\qquad
 \overline{K}\subset V,\qquad
 \overline V\subset V'\quad\text{and}\quad \overline{V'}\subset\Omega.
\]

Let $\phi_j=\eta_j*\phi$, where $\{\eta_j\}_{j=1}^{\infty}$ is a standard sequence of mollifiers. By the argument of mollification (cf.~\cite[Lemma~11]{FiscellaServadeiValdinoci2015} and~\cite[Section~6.4]{Leoni2023}), for all sufficiently large $j$,
\[
\phi_j\in C_c^\infty(V),\qquad
0\le\phi_j\le\|\phi\|_\infty,
\qquad \phi_j\to\phi\ \text{in }W^{s,p}(\mathbb R^n).
\]
After passing to a subsequence if necessary, we may assume that
$\phi_j(x)\to\phi(x)$ for almost every $x\in \mathbb R^n$. Since all the functions $\phi_j\in C_c^\infty(V)$ are admissible test functions in Definition~\ref{def:joint-order}, to show that \eqref{L1-integral} and
\eqref{eq:joint-flux} remain valid for $\phi$, it suffices to show 
\begin{equation}\label{s22:sup-phi}
	\int_{\mathbb R^n}\int_{\mathbb R^n}
	\frac{\bigl|J_v(x,y)-J_u(x,y)\bigr|\bigl|\phi(x)-\phi(y)\bigr|}{|x-y|^{n+sp}}\,dy\,dx<\infty
\end{equation}
and
\begin{equation}\label{s22:phi-phi}
	\int_{\mathbb R^n}\int_{\mathbb R^n}
	\frac{\bigl|(\phi_j-\phi)(x)-(\phi_j-\phi)(y)\bigr|
		\bigl|J_v(x,y)-J_u(x,y)\bigr|}{|x-y|^{n+sp}}\,dy\,dx\longrightarrow 0
		\quad\text{as }j\to\infty.
\end{equation}

	To get \eqref{s22:sup-phi}, by $\operatorname{supp}\phi\subset K\subset V'$, we rewrite
\begin{align*}
\int_{\mathbb R^n}\int_{\mathbb R^n}&
	\frac{\bigl|J_v(x,y)-J_u(x,y)\bigr|\bigl|\phi(x)-\phi(y)\bigr|}{|x-y|^{n+sp}}\,dy\,dx\\
	&=\int_{V'}\int_{V'}
\frac{|\phi(x)-\phi(y)|\,|J_v(x,y)-J_u(x,y)|}{|x-y|^{n+sp}}\,dy\,dx\\
    &\qquad+2\int_{V'}\int_{\mathbb R^n\setminus V'}
	\frac{|\phi(x)-\phi(y)|\,|J_v(x,y)-J_u(x,y)|}{|x-y|^{n+sp}}\,dy\,dx:= \mathcal{I}_1+ \mathcal{I}_2. 
\end{align*}
 For the term $\mathcal I_1$, the triangle inequality gives
\[
|J_v(x,y)-J_u(x,y)|
\le |v(x)-v(y)|^{p-1}+|u(x)-u(y)|^{p-1}.
\]
Raising this inequality to the conjugate power $p'=p/(p-1)$ and using $(a+b)^{p'}\le2^{p'-1}(a^{p'}+b^{p'})$ for nonnegative $a$ and  $b$, we obtain
\[
|J_v(x,y)-J_u(x,y)|^{p'}
\le C_p\bigl(|v(x)-v(y)|^p+|u(x)-u(y)|^p\bigr).
\]
Since $u,v\in W^{s,p}(V')$, we have
\begin{equation}\label{eq:detailed-joint-pprime}
\int_{V'}\int_{V'}
\frac{|J_v(x,y)-J_u(x,y)|^{p'}}{|x-y|^{n+sp}}\,dy\,dx<\infty.
\end{equation}
It follows from {H\"older's inequality} and $\phi\in W^{s, p}(\mathbb R^n)$ that
\begin{align}
&\mathcal{I}_1=\int_{V'}\int_{V'}
\frac{|\phi(x)-\phi(y)|\,|J_v(x,y)-J_u(x,y)|}{|x-y|^{n+sp}}\,dy\,dx\notag\\
\le&\left(\int_{V'}\int_{V'}
\frac{|J_v(x,y)-J_u(x,y)|^{p'}}{|x-y|^{n+sp}}\,dy\,dx\right)^{1/p'}\left(\int_{V'}\int_{V'}
\frac{|\phi(x)-\phi(y)|^p}{|x-y|^{n+sp}}\,dy\,dx\right)^{1/p}<\infty.\label{s22:partial-integral}
\end{align}

To estimate the  term $\mathcal{I}_2$,  since $\operatorname{supp}\phi\subset K\subset V$, we have
\begin{equation}\label{eq:V-V}
\mathcal I_2=2\int_{V}\int_{\mathbb R^n\setminus V'}
\frac{\bigl|\phi(x)-\phi(y)\bigr|
	\bigl|J_v(x,y)-J_u(x,y)\bigr|}{|x-y|^{n+sp}}\,dy\,dx.
\end{equation}
Let $\zeta\in C_c^\infty(\Omega)$, $0\le\zeta\le1$,
such that $\zeta=1$ on a neighborhood of $\overline V$ and
$\operatorname{supp}\zeta\subset V'$. 
Taking $\zeta$ as a test function in \eqref{L1-integral} yields
\[
\int_{\mathbb R^n}\int_{\mathbb R^n}
\frac{|\zeta(x)-\zeta(y)|\,|J_v(x,y)-J_u(x,y)|}{|x-y|^{n+sp}}\,dy\,dx<\infty.
\]
Since $\zeta(x)-\zeta(y)=1$ whenever $x\in V$ and $y\notin V'$, we have
\begin{equation}\label{eq:detailed-joint-remote}
	\int_V\int_{\mathbb R^n\setminus V'}
	\frac{|J_v(x,y)-J_u(x,y)|}{|x-y|^{n+sp}}\,dy\,dx<\infty.
\end{equation}

Moreover, because $\phi=0$ outside ${K}\subset V$, for $(x,y)\in V\times (\mathbb R^n\setminus V')$, we have $|\phi(x)-\phi(y)|=|\phi(x)|\leq \|\phi\|_\infty$. Thus, by \eqref{eq:V-V} and \eqref{eq:detailed-joint-remote},
\begin{align*}
	\mathcal{I}_2=2\int_{V}\int_{\mathbb R^n\setminus V'}&
	\frac{|\phi(x)-\phi(y)|\,|J_v(x,y)-J_u(x,y)|}{|x-y|^{n+sp}}\,dy\,dx\\
	&\leq {2}\|\phi\|_\infty \int_V\int_{\mathbb R^n\setminus V'}
	\frac{|J_v(x,y)-J_u(x,y)|}{|x-y|^{n+sp}}\,dy\,dx<\infty.
\end{align*}
Combining this  with the estimate of $\mathcal I_1$ in \eqref{s22:partial-integral} yields \eqref{s22:sup-phi}.

We turn to prove \eqref{s22:phi-phi}. Since $\operatorname{supp}\phi\subset V'$ and $\phi_j{\in} C_c^{\infty}({V})$ for sufficiently large $j$, we also rewrite
\begin{align*}
\int_{\mathbb R^n}\int_{\mathbb R^n}&
	\frac{\bigl|(\phi_j-\phi)(x)-(\phi_j-\phi)(y)\bigr|
		\bigl|J_v(x,y)-J_u(x,y)\bigr|}{|x-y|^{n+sp}}\,dy\,dx\\
		&=\int_{V'}\int_{V'}
\frac{\bigl|(\phi_j-\phi)(x)-(\phi_j-\phi)(y)\bigr|
\bigl|J_v(x,y)-J_u(x,y)\bigr|}{|x-y|^{n+sp}}\,dy\,dx\\
       &\quad+2\int_{V'}\int_{\mathbb R^n\setminus V'}
\frac{\bigl|(\phi_j-\phi)(x)-(\phi_j-\phi)(y)\bigr|
	\bigl|J_v(x,y)-J_u(x,y)\bigr|}{|x-y|^{n+sp}}\,dy\,dx:=\mathcal{J}_1+\mathcal{J}_2 
\end{align*}
For the term $\mathcal{J}_1$, by {H\"older's inequality} and
\eqref{eq:detailed-joint-pprime}, we obtain
\begin{align*}
\mathcal J_1\leq\left(\int_{V'}\int_{V'}
\frac{|J_v(x,y)-J_u(x,y)|^{p'}}{|x-y|^{n+sp}}\,dy\,dx
\right)^{1/p'}
[\phi_j-\phi]_{W^{s,p}(\mathbb R^n)}\longrightarrow 0
\quad\text{as }j\to\infty.
\end{align*}
{For the term $\mathcal{J}_2$,} similarly to \eqref{eq:V-V}, we have 
\[
\mathcal{J}_2=2\int_{V}\int_{\mathbb R^n\setminus V'}
\frac{\bigl|(\phi_j-\phi)(x)-(\phi_j-\phi)(y)\bigr|
	\bigl|J_v(x,y)-J_u(x,y)\bigr|}{|x-y|^{n+sp}}\,dy\,dx.
\]
Let  $(x, y)\in V\times(\mathbb R^n\setminus V')$.
Since $\phi_j(y)=\phi(y)=0$, we obtain
\[
\frac{\bigl|(\phi_j-\phi)(x)-(\phi_j-\phi)(y)\bigr|}{|x-y|^{n+sp}}
\bigl|J_v(x,y)-J_u(x,y)\bigr|
\le\frac{2\|\phi\|_\infty}{|x-y|^{n+sp}}
\bigl|J_v(x,y)-J_u(x,y)\bigr|.
\]
By \eqref{eq:detailed-joint-remote}, we know that the right-hand side of the above inequality is integrable on $V\times(\mathbb R^n\setminus V')$. Since $\phi_j(x)\to\phi(x)$ for almost every $x\in \mathbb R^n$, the Lebesgue dominated convergence theorem gives 
$$\mathcal J_2 \rightarrow 0
	\quad\text{as }j\to\infty.$$
Thus, we obtain \eqref{s22:phi-phi} and the proof is complete.
\end{proof}

Based on Lemma~\ref{s2:compact-tests}, in the following, we construct two explicit classes of nonnegative functions  allowed as test functions in Definition~\ref{def:joint-order}. 
\begin{lemma}\label{s2:inverse-tests}
Let $n\ge1$, $0<s<1$, $1<p<\infty$, $m\ge1$, $q>0$ and $\varepsilon>0$. Suppose that $u$ and $v$ satisfy \eqref{eq:profiles}
and that $\eta\in C_c^\infty(\Omega)$ is nonnegative. Then the function
\[
\phi_\varepsilon=\frac{\eta^m}{(v-u+\varepsilon)^q}
\in W^{s,p}(\mathbb R^n)
\]
is nonnegative, bounded on $\mathbb R^n$, and {has} compact support in $\Omega$. In particular, it is an admissible  test function for Definition~\ref{def:joint-order}.
\end{lemma}

\begin{proof}
The assumptions $u\leq v$ a.e. and continuity in $\Omega$ imply
$v-u\ge0$ at every point of $\Omega$. For fixed
$\varepsilon>0$ and $t\ge0$, we have
\[
0<(t+\varepsilon)^{-q}\le\varepsilon^{-q},\qquad
\left|\frac{d}{dt}(t+\varepsilon)^{-q}\right|
=q(t+\varepsilon)^{-q-1}\le q\varepsilon^{-q-1}.
\]
Thus $t\mapsto(t+\varepsilon)^{-q}$ is bounded and $q\varepsilon^{-q-1}$-Lipschitz on
$[0,\infty)$. Moreover, since $\eta\in C_c^\infty(\Omega)$ and $m\geq 1$, we have
$$\|\phi_\varepsilon\|_\infty\leq \|\eta\|_{\infty}^m \varepsilon^{-q}\quad\text{and}\quad \operatorname{supp} \phi_\varepsilon=  \operatorname{supp}\eta \Subset\Omega.$$
Therefore, $\phi_\varepsilon$ is bounded on $\mathbb R^n$ and has compact support in $\Omega$.
{
Now, we prove \[
\phi_\varepsilon=\frac{\eta^m}{(v-u+\varepsilon)^q}
\in W^{s,p}(\mathbb R^n)
\]
To get this, choose bounded open sets $K$ and $V$ with
$\operatorname{supp}\eta\Subset K$ and
$\overline K\subset V\Subset \Omega$. Then we adopt the proof strategy of Lemma~\ref{s2:compact-tests}, using $\operatorname{supp}\eta\subset V$ to split the integral over $\mathbb R^n\times \mathbb R^n$ into integrals over $V\times V$ and $V\times (\mathbb R^n\setminus V).$} Moreover, the $q\varepsilon^{-q-1}$-Lipschitz property of $t\mapsto(t+\varepsilon)^{-q}$ gives
\begin{align*}
&\bigl|(v(x)-u(x)+\varepsilon)^{-q}
 -(v(y)-u(y)+\varepsilon)^{-q}\bigr|\le q \varepsilon^{-q-1}
 |v(x)-u(x)-v(y)+u(y)|.
\end{align*}
 Because $m\ge1$ and $\eta\in C_c^\infty(\Omega)$,
 for any $x,y\in V$, we have
\begin{align*}
|\phi_\varepsilon(x)-\phi_\varepsilon(y)|&\leq \left|\frac{\eta(x)^m-\eta(y)^m}{(v(x)-u(x)+\varepsilon)^{q}}\right|+\left|\eta(y)^m\right|\bigl|(v(x)-u(x)+\varepsilon)^{-q}
-(v(y)-u(y)+\varepsilon)^{-q}\bigr|\\
&\le\varepsilon^{-q}|\eta(x)^m-\eta(y)^m|+\|\eta\|_\infty^m q\varepsilon^{-q-1}|v(x)-u(x)-v(y)+u(y)|.
\end{align*}
 After raising to the $p$-th power and integrating over $(x, y)\in V\times V$, we obtain
\begin{align}
	\int_V\int_V \frac{|\phi_\varepsilon(x)-\phi_\varepsilon(y)|^p}{|x-y|^{n+sp}}\, dy\, dx&
	\leq C_p \varepsilon^{-qp} \int_V\int_V\frac{|\eta(x)^m-\eta(y)^m|^p}{|x-y|^{n+sp}}	\,dy\,dx\notag\\
	&\qquad+C_p \|\eta\|_\infty^{mp} q^p\varepsilon^{-p(q+1)} [u-v]_{W^{s, p}(V)}^p.\label{s22:inter-V}
\end{align} 
Because $|\eta(x)^m-\eta(y)^m|\leq \|\nabla(\eta^m)\|_\infty |x-y|$, we have 
\[
 \int_V\int_V\frac{|\eta(x)^m-\eta(y)^m|^p}{|x-y|^{n+sp}}
 \,dy\,dx
 \le C_\eta\int_0^{\operatorname{diam}V}r^{p-sp-1}\,dr<\infty.
\]
Combining this with $u-v\in W^{s, p}(V)$ yields that the left-hand side of inequality \eqref{s22:inter-V} is finite.

Since
$\operatorname{supp}\eta\Subset V$, we have 
\[
d=\operatorname{dist}
\bigl(\operatorname{supp}\eta,
\mathbb R^n\setminus V\bigr)>0.
\]  
For $(x, y)\in V\times(\mathbb R^n\setminus V)$, we have $|\phi_\varepsilon(x)-\phi_\varepsilon(y)|=|\phi_\varepsilon{(x)}|$. Therefore, we get
\begin{align}
\int_V\int_{\mathbb R^n\setminus V}
\frac{|\phi_\varepsilon(x)-\phi_\varepsilon(y)|^p}{|x-y|^{n+sp}}&\,dy\,dx=\int_V\int_{\mathbb R^n\setminus V}
 \frac{|\phi_\varepsilon(x)|^p}{|x-y|^{n+sp}}\,dy\,dx\notag\\
 &\le
 {|\mathbb S^{n-1}|}
 \|\phi_\varepsilon\|_{L^p(V)}^p\int_d^\infty \frac{1}{t^{sp+1}}\, dt\leq \frac{|\mathbb S^{n-1}|}{sp\,d^{sp}} \|{\phi_\varepsilon}\|_\infty^p|V|\notag\\
 &{\qquad\qquad\qquad\qquad\qquad\qquad\qquad\leq\frac{|\mathbb S^{n-1}|}{sp\,d^{sp}\varepsilon^{pq}}\|\eta\|_{\infty}^{mp} |V|<\infty.}\label{s22:integral}
\end{align}
Hence
$\phi_\varepsilon\in W^{s,p}(\mathbb R^n)$. 

As we have shown that $\phi_\varepsilon\in W^{s,p}(\mathbb R^n)$ is nonnegative and bounded,  and its support is compactly contained in $\Omega$, 
it follows directly from Lemma~\ref{s2:compact-tests} that it is an admissible test function for Definition~\ref{def:joint-order}.
\end{proof}

\begin{lemma}\label{s22:lem-for-1.2}
Let $n\ge1$, $0<s<1$, $1<p<\infty$ and $\varepsilon>0$. Suppose that $u$ and $v$ satisfy \eqref{eq:general-profiles} and that $\eta\in C_c^\infty(\Omega)$ is nonnegative. Define
\[
\begin{aligned}
	T_\varepsilon(t)
	&=\max\left\{1-\frac{t}{\varepsilon},0\right\},
	\qquad t\ge0,\\
	\phi_\varepsilon(x)
	&=\eta(x)T_\varepsilon(v(x)-u(x)),
	\qquad {\text{a.e. }}x\in\Omega,
\end{aligned}
\]
and extend $\phi_\varepsilon$ by zero outside $\Omega$. Then $\phi_\varepsilon\in W^{s, p}(\mathbb R^n)$ is nonnegative, bounded on $\mathbb R^n$, and has compact support in $\Omega$. In particular, it is an admissible  test function for Definition~\ref{def:joint-order}.
\end{lemma}
\begin{proof}
	{As in} the proof of Lemma~\ref{s2:inverse-tests}, we only need to show that $\phi_\varepsilon\in W^{s, p}(\mathbb R^n)$ is nonnegative, bounded on $\mathbb R^n$, and {has} compact support in $\Omega$. Then Lemma~\ref{s2:compact-tests} implies that   $\phi_\varepsilon$ is an admissible  test function for Definition~\ref{def:joint-order}.
	
	The function $T_\varepsilon$ is nonincreasing and
	satisfies
\begin{equation}\label{s22:T-bound}
	0\le T_\varepsilon(t)\le1
	\quad\text{for every }t\ge0,
\end{equation}
	and 
\begin{equation}\label{s22:T-lip}
	|T_\varepsilon(t)-T_\varepsilon(t')|
	\le \varepsilon^{-1}|t-t'|\quad \text{for any } t,t'\ge0.
\end{equation}
	Thus $T_\varepsilon$ is bounded and $\varepsilon^{-1}$-Lipschitz
	continuous for each fixed $\varepsilon>0$. Moreover, since $\eta\in C_c^\infty(\Omega)$ is nonnegative, we have 
	\begin{equation*}
		0\leq \phi_\varepsilon\leq \|\eta\|_{\infty}<\infty\quad\text{and}\quad  \operatorname{supp}\phi_\varepsilon\subset \operatorname{supp}\eta\Subset\Omega.
	\end{equation*}
	Hence $\phi_\varepsilon$ is nonnegative,  bounded on $\mathbb R^n$, and has compact support in $\Omega$.
	
	The remainder is to verify $\phi_\varepsilon\in W^{s, p}(\mathbb R^n)$.
	 Choose a bounded open set
	$V$ with $\operatorname{supp}\eta\Subset V\Subset\Omega$. {Then we split the integral over $\mathbb R^n\times \mathbb R^n$ into integrals over $V\times V$ and $V\times (\mathbb R^n\setminus V)$  by $\operatorname{supp}\eta\subset V$. }
	Since
	\[
	u,v\in W_{\mathrm{loc}}^{s,p}(\Omega),
	\]
	we have
	\[
	v-u\in W_{\mathrm{loc}}^{s,p}(\Omega).
	\]
	By \eqref{s22:T-bound}, \eqref{s22:T-lip} and
	the smoothness of $\eta$,  for {almost every} $x,y\in V$, we have
	\begin{align*}
		|\phi_\varepsilon(x)-\phi_\varepsilon(y)|&\leq |\eta(x)-\eta(y)|\bigl|T_\varepsilon(v(x)-{u(x)})\bigr|+|\eta(y)|\bigl|T_\varepsilon(v(x)-u(x))-T_\varepsilon(v(y)-u(y))\bigr|\\
		&\le
		|\eta(x)-\eta(y)|
		+\varepsilon^{-1}\|\eta\|_\infty
		|v(x)-u(x)-v(y)+u(y)|.
	\end{align*}
	Since both $\eta$ and $v-u$ belong to $W^{s, p}(V)$, we obtain
	\begin{equation}\label{s22:inte-v}
		\int_V\int_V \frac{	|\phi_\varepsilon(x)-\phi_\varepsilon(y)|^p}{|x-y|^{n+sp}}\, dy\, dx\leq C_p [\eta]_{W^{s, p}(V)}^p+C_p\varepsilon^{-p}\|\eta\|_\infty^p [v-u]_{W^{s, p}(V)}^p<\infty.
	\end{equation}
	
Furthermore, the same {argument} as in \eqref{s22:integral}	yields that the fractional Sobolev energy over $V\times(\mathbb R^n\setminus V)$ is  finite. This, together with \eqref{s22:inte-v}, shows that $\phi_\varepsilon\in W^{s, p}(\mathbb R^n)$, which completes the proof.
%
\end{proof}

\subsection{Some fundamental inequalities}\label{s2:scalar-comparison}
We collect below several standard inequalities that will be used in the remainder of the paper. For the first two, see, for example,
\cite[formula (2.2)]{ref13}, \cite[formula (3.10)]{GarainLindgren2024},
\cite[Lemma 2.1(c)]{DieningKimLeeNowak2025} and \cite[p.~98]{Lindqvist2019}. For any $A,B\in\mathbb R$, we have
\begin{align}
\bigl||A|^{p-2}A-|B|^{p-2}B\bigr|
&\le2^{2-p}|A-B|^{p-1}, &&1<p\le2,\label{s2:scalar-sub}\\
\bigl||A|^{p-2}A-|B|^{p-2}B\bigr|
&\le C_p(|A|+|B|)^{p-2}|A-B|, &&p>2.\label{s2:scalar-super}
\end{align}

The function $t\mapsto|t|^{p-2}t$ is odd and strictly increasing for $p>1$.
For two functions $u(x)$ and $v(x)$, consider the nonlinear difference
\begin{equation}\label{s2:flux}
J_v(x,y)-J_u(x,y).
\end{equation}
It changes sign when $x$ and $y$ are exchanged, and the strict
monotonicity of  $t\mapsto|t|^{p-2}t$ gives
\begin{equation}\label{s2:sign}
\operatorname{sgn}\bigl[J_v(x,y)-J_u(x,y)\bigr]
=\operatorname{sgn}\bigl(v(x)-u(x)-v(y)+u(y)\bigr).
\end{equation}
In particular, \eqref{s2:flux} vanishes when
$v(x)-u(x)=v(y)-u(y)$.

Moreover, the function $t\mapsto t^+=\max\{t, 0\}$  is
nondecreasing and 1-Lipschitz. For two  functions $u(x)$ and $v(x)$, we have
\begin{align}\label{sgn-+}
\bigl(u(x)-v(x)-u(y)+v(y)\bigr)\bigl((u(x)-v(x))^+-(u(y)-v(y))^+\bigr)\ge0.
\end{align}
Indeed, if $(u(x)-v(x))^+=(u(y)-v(y))^+$, the above {inequality} is obvious; if $(u(x)-v(x))^+\ne(u(y)-v(y))^+$, both $\bigl(u(x)-v(x)-u(y)+v(y)\bigr)$ and $\bigl((u(x)-v(x))^+-(u(y)-v(y))^+\bigr)$ are
nonzero and have exactly the same sign.  

Combining \eqref{s2:sign} and \eqref{sgn-+} yields
\begin{equation}\label{eq:detailed-comparison-sign}
\bigl[J_u(x,y)-J_v(x,y)\bigr]
\bigl((u(x)-v(x))^+-(u(y)-v(y))^+\bigr)\ge0,
\end{equation}
where the inequality is strict  whenever $(u(x)-v(x))^+\ne(u(y)-v(y))^+$.

For later use, we give the following elementary inequality.

\begin{lemma}\label{s2:cutoff-scalar}
Let $m\ge1$, $q>0$, $0\le k<1$, and $0<t<1$.
If $1-k^m/t^q>0$, then
\begin{equation}\label{s2:cutoff-scalar-estimate}
 (1-t)^{m-1}\left(1-\frac{k^m}{t^q}\right)
 \le m\max\{1,m/q\}^{m-1}(1-k)^m.
\end{equation}
\end{lemma}

\begin{proof}
For every $a>0$ and $0\le k<1$,
\[
 1-k^a\le\max\{1,a\}(1-k).
\]
Indeed, if $0<a\le1$, then $k^a\ge k$; if $a>1$, then
$1-k^a=a\int_k^1\tau^{a-1}\,d\tau\le a(1-k)$.
Since the assumption $1-k^m/t^q>0$ gives $t>k^{m/q}$, we have
\begin{equation}\label{s2:lem-1}
0<1-t\le1-k^{m/q}\le\max\{1,m/q\}(1-k).
\end{equation}
Because $0<t<1$, we also have
\begin{equation}\label{s2:lem-2}
 0<1-\frac{k^m}{t^q}\le1-k^m\le m(1-k).
\end{equation}
Raising the  bound \eqref{s2:lem-1} to the power $m-1\ge0$ and multiplying by the bound \eqref{s2:lem-2}  yields \eqref{s2:cutoff-scalar-estimate}. The argument
also covers $m=1$ and $k=0$.
\end{proof}

\subsection{Dirichlet solvability and regularity}\label{s2:published-inputs}
The following lemmas provide the Dirichlet solvability and
interior regularity needed for the auxiliary homogeneous solutions
in the pointwise comparison argument.

For $n\ge1$, we give the Dirichlet solvability theorem of
Brasco--Lindgren--Schikorra~\cite[Proposition~2.12]{ref03}.

\begin{lemma}\label{s2:dirichlet}
Let $n\ge1$, $0<s<1$ and $1<p<\infty$, and let $\Omega_0\Subset\Omega_1\subset\mathbb R^n$ be two open and bounded sets. If
\[
 g\in W^{s,p}(\Omega_1)\cap L_{sp}^{p-1}(\mathbb R^n),
 \qquad f\in L^\infty(\Omega_0),
\]
then there is a unique  solution
$u\in X^{s, p}_{g}(\Omega_0, \Omega_1)$  such that for every $\phi\in X^{s, p}_{0}(\Omega_0, \Omega_1)$,
\[
 \int_{\mathbb R^n}\int_{\mathbb R^n}
 \frac{J_u(x,y)
 (\phi(x)-\phi(y))}{|x-y|^{n+sp}}\,dy\,dx
 {=\int_{\Omega_0}f\phi\,dx.}
\]
\end{lemma}

{The following regularity results follow from {Di Castro--Kuusi--Palatucci}
\cite[Theorem~1.2]{ref08} and {Brasco--Lindgren--Schikorra}
\cite[Theorem~3.1 and Theorem~5.2]{ref03}. See also~\cite{ref07,IannizzottoMosconiSquassinaNote2016}.
{
\begin{lemma}
\label{s2:regularity}
Let $n\ge1$, $0<s<1$ and $1<p<\infty$, and let $\Omega\subset\mathbb R^n$ be open. Let
$u\in W^{s,p}_{\mathrm{loc}}(\Omega)\cap L_{sp}^{p-1}(\mathbb R^n)$
be a fractional $p$-harmonic function in $\Omega$.
Then $u$ is locally H\"older continuous in $\Omega$.
If $p\ge2$, $u$ belongs to
$C^{0,\gamma}_{\mathrm{loc}}(\Omega)$ for every
\begin{equation}\label{s2:holder-range}
 0<\gamma<\min\left\{1,\frac{sp}{p-1}\right\}.
\end{equation}
\end{lemma}
}

{In view of Lemma~\ref{s2:regularity}, we always take the continuous
representatives of fractional $p$-harmonic functions
in $\Omega$ throughout this paper.}

The next elementary observation ensures that the H\"older exponent
required in the superquadratic case can be
chosen within the regularity range above.

\begin{lemma}\label{s4:compatible-exponents}
For every $p>2$ and $0<s<1$, the interval
\begin{equation}\label{s4:exponent-interval}
 \max\left\{0,\frac{sp-2}{p-2}\right\}
 <\gamma<\min\left\{1,\frac{sp}{p-1}\right\}
\end{equation}
is nonempty.
\end{lemma}

\begin{proof}
Because $0<s<1$ and $p/(p-1)>1$, both $1$ and
$sp/(p-1)$ exceed $s$.  Let
\[
 \gamma=\frac{s+\min\{1,sp/(p-1)\}}{2}.
\]
Then 
\begin{equation}\label{s24:lem}
0<s<\gamma<\min\{1,sp/(p-1)\}\le1.
\end{equation}
Multiplying $\gamma>s$
by $p-2>0$ gives $\gamma(p-2)>sp-2s.$
Since $0<s<1$, we further have
\[
 \gamma(p-2)>sp-2s>sp-2.
\]
Dividing by $p-2$ gives
$\gamma>(sp-2)/(p-2)$, while $\gamma>s>0$.
Combining this with \eqref{s24:lem} yields that
$\gamma$ belongs to the open interval
\eqref{s4:exponent-interval}.  Hence, the interval is
nonempty for every $p>2$ and $0<s<1$.
\end{proof}

\section{Proof of Proposition~\ref{thm:general-weak}}
\label{sec:general-weak}
\begin{proof}[Proof of Proposition~\ref{thm:general-weak}]
Let $\{u<v\}$ denote the set $\{x\in \mathbb R^n: u(x)<v(x)\}$.	If $|\{u<v\}|=0$, then $u=v$  almost everywhere in $\mathbb R^n$, and there is nothing to prove. Hence it suffices to show that if $|\{u<v\}|>0$, then 
\begin{equation}\label{s3:measure-zero}
	|\{u=v\}\cap\Omega|=0,
\end{equation}
where $\{u=v\}$ denotes the set $\{x\in \mathbb R^n: u(x)=v(x)\}$, since \eqref{s3:measure-zero} implies that $u<v$ a.e. in $\Omega$.

	For every $\varepsilon>0$ and {every nonnegative function $\eta\in C_c^\infty(\Omega)$}, let $T_\varepsilon$ and $\phi_\varepsilon$ be as in Lemma~\ref{s22:lem-for-1.2}. Then Lemma~\ref{s22:lem-for-1.2} implies that $\phi_\varepsilon$ is an admissible test function for Definition~\ref{def:joint-order}. Therefore, by letting
	$$g_\varepsilon(x, y):=\frac{\phi_\varepsilon(x)-\phi_\varepsilon(y)}
	{|x-y|^{n+sp}}
	\bigl(J_v(x,y)-J_u(x,y)\bigr),$$
	we have $g_\varepsilon\in L^1(\mathbb R^n\times\mathbb R^n)$ and 
\begin{equation}\label{eq:detailed-joint-trunc}
\int_{\mathbb R^n}\int_{\mathbb R^n}
g_\varepsilon(x, y)\,dy\,dx\ge0.
\end{equation}
Moreover, since $\eta\in C^\infty_c(\Omega)$ is nonnegative, applying it as a test function to
Definition~\ref{def:joint-order} gives
\begin{equation}\label{s3:g-upper-inte}
	\frac{|\eta(x)-\eta(y)|}{|x-y|^{n+sp}}
	\bigl|J_v(x,y)-J_u(x,y)\bigr|\in L^1(\mathbb R^n\times\mathbb R^n).
\end{equation}

We next establish the following pointwise bound: for almost every pair $(x,y)\in\mathbb R^n\times\mathbb R^n$,
\begin{equation}\label{s3:bound-g}
	g_\varepsilon(x, y)\leq \frac{|\eta(x)-\eta(y)|}{|x-y|^{n+sp}}
	\bigl|J_v(x,y)-J_u(x,y)\bigr|.
\end{equation}

To show this, by the definition of $\phi_\varepsilon$,
a direct computation gives
\begin{equation}\label{eq:detailed-joint-product}
\begin{aligned}
\phi_\varepsilon(x)-\phi_\varepsilon(y)&=
\frac{\eta(x)+\eta(y)}{2}
\Bigl[
T_\varepsilon(v(x)-u(x))-
T_\varepsilon(v(y)-u(y))
\Bigr]\\
&\qquad+
\frac{
T_\varepsilon(v(x)-u(x))
+
T_\varepsilon(v(y)-u(y))
}{2}
\bigl(\eta(x)-\eta(y)\bigr).
\end{aligned}
\end{equation}
Since $u, v\in W^{s, p}_{\rm loc}(\Omega)$ and $u\leq v$ a.e. in $\mathbb R^n$, we have
\[
v-u\ge 0
\qquad\text{almost everywhere in }\mathbb R^n.
\]
Moreover, both $u$ and $v$ are finite almost everywhere.
By \eqref{s2:sign}, for almost every pair $(x,y)\in\mathbb R^n\times\mathbb R^n$, 
$J_v(x,y)-J_u(x,y)$ has the same sign as
\[
(v(x)-u(x))-(v(y)-u(y)).
\]
Since $T_\varepsilon$ is nonincreasing, the difference
\[
T_\varepsilon\bigl(v(x)-u(x)\bigr)-T_\varepsilon\bigl(v(y)-u(y)\bigr)
\]
has the opposite sign to $J_v(x,y)-J_u(x,y)$, or vanishes. Furthermore, since $\eta$ is nonnegative, it follows that
\begin{equation}\label{s3:first-term}
\frac{\eta(x)+\eta(y)}{2}\Bigl[
T_\varepsilon(v(x)-u(x))-
T_\varepsilon(v(y)-u(y))
\Bigr]\bigl(J_v(x,y)-J_u(x,y)\bigr)\le0.
\end{equation}
On the other hand, recall from \eqref{s22:T-bound} that
\[
0\le\frac{T_\varepsilon(v(x)-u(x))+T_\varepsilon(v(y)-u(y))}{2}\le1.
\]
Substituting this and \eqref{s3:first-term} into
\eqref{eq:detailed-joint-product}, we obtain
\begin{equation}\label{eq:detailed-joint-majorant}
(\phi_\varepsilon(x)-\phi_\varepsilon(y))
\bigl(J_v(x,y)-J_u(x,y)\bigr)
\le |\eta(x)-\eta(y)|
\bigl|J_v(x,y)-J_u(x,y)\bigr|,
\end{equation}
which gives \eqref{s3:bound-g} by dividing both sides by $|x-y|^{n+sp}$.

We now pass to the limit as
$\varepsilon\downarrow0$.
Choose an arbitrary sequence
$\varepsilon_j\downarrow0$.
For every $t\ge0$, the definition of
$T_{\varepsilon_j}$ gives
\[
\lim_{j\to\infty}T_{\varepsilon_j}(t)
=
\begin{cases}
1,&t=0,\\
0,&t>0.
\end{cases}
\]
Consequently, for almost every $x\in\mathbb R^n$, we have
\[
\phi_{\varepsilon_j}(x)
\longrightarrow
\eta(x)\mathbf1_{\{u=v\}}(x)\quad \text{as }j\to\infty.
\]
Since $u$ and $v$ are finite almost everywhere,
for almost every pair $(x,y)\in\mathbb R^n\times\mathbb R^n$, we have
\begin{equation*}\label{s3:limit}
\lim_{{j}\to\infty}g_{\varepsilon_j}(x, y)=g(x, y):=\frac{
\eta(x)\mathbf1_{\{u=v\}}(x)
-
\eta(y)\mathbf1_{\{u=v\}}(y)
}{|x-y|^{n+sp}}
\bigl(J_v(x,y)-J_u(x,y)\bigr).
\end{equation*}

By \eqref{s3:g-upper-inte} and \eqref{s3:bound-g}, applying Fatou's lemma to the sequence $\{g_{\varepsilon_j}\}_{j=1}^{\infty}$ yields
\begin{equation*}
	\limsup_{j\to\infty}
	\int_{\mathbb R^n}\int_{\mathbb R^n}
	g_{\varepsilon_j}(x, y)\,dy\,dx\leq
	\int_{\mathbb R^n}\int_{\mathbb R^n}
	g(x, y)\,dy\,dx.
\end{equation*}
Combining this with \eqref{eq:detailed-joint-trunc}, we get
\begin{equation}\label{s3:ggeq0}
	\int_{\mathbb R^n}\int_{\mathbb R^n}
	g(x, y)\,dy\,dx\geq 0.
	\end{equation}

Next, we claim that for almost every pair $(x,y)\in\mathbb R^n\times\mathbb R^n$, the limiting function 
\begin{equation}\label{s3:gleq0}
	g(x, y)\leq 0.
\end{equation}
To verify this, we divide the argument into the following four cases.

{\it Case 1.} If $u(x)=v(x)$ and $u(y)=v(y)$, then
\[
v(x)-u(x)=v(y)-u(y)=0.
\]
Hence $J_v(x,y)-J_u(x,y)$ vanishes by \eqref{s2:sign}, and so does $g(x, y)$.

{\it Case 2.} If $u(x)<v(x)$ and $u(y)<v(y)$, then
\[
\mathbf1_{\{u=v\}}(x)
=
\mathbf1_{\{u=v\}}(y)=0,
\]
and hence $g(x,y)$ is zero.

{\it Case 3.} If $u(x)=v(x)$ and $u(y)<v(y)$, then
\[
v(x)-u(x)=0<v(y)-u(y).
\]
By \eqref{s2:sign}, we have $J_v(x,y)-J_u(x,y)<0$. Moreover, in this case,
\[\eta(x)\mathbf1_{\{u=v\}}(x)-\eta(y)\mathbf1_{\{u=v\}}(y) =\eta(x)\geq 0,\]
and therefore  $g(x, y)\leq 0$.

{\it Case 4.} If $u(x)<v(x)$ and $u(y)=v(y)$, similar reasoning to Case 3 shows that $g(x, y)\leq 0$.

Since these four cases exhaust all possibilities
up to sets of measure zero, we have proved \eqref{s3:gleq0}. 

Combining \eqref{s3:gleq0} with \eqref{s3:ggeq0}, we have
\[
0=\int_{\mathbb R^n}\int_{\mathbb R^n} g(x, y)\, dy\, dx=\int_{\mathbb R^n}\int_{\mathbb R^n}
\frac{\eta(x)\mathbf1_{\{u=v\}}(x)-\eta(y)\mathbf1_{\{u=v\}}(y)}{|x-y|^{n+sp}}
\bigl(J_v(x,y)-J_u(x,y)\bigr)\,dy\,dx.
\]
Since 
\[
\mathbb R^n=\{u=v\}\cup\{u<v\}
\]
up to a {set of Lebesgue measure zero}, we split the integral of $g(x, y)$ according
to these two sets. By repeating the arguments in Cases $1-4$ above, the contributions from
$\{u=v\}\times\{u=v\}$ and
$\{u<v\}\times\{u<v\}$ vanish. Interchanging $x$ and $y$ in one of the two
remaining integrals,
we further obtain
\begin{equation}\label{eq:detailed-cross-limit}
0=-2\int_{\{u=v\}}\int_{\{u<v\}}
\frac{\eta(x)\,|J_v(x,y)-J_u(x,y)|}{|x-y|^{n+sp}}\,dy\,dx.
\end{equation}
Moreover, as in Case 3, if $u(x)=v(x)$ and $u(y)<v(y)$, we have
$$J_v(x,y)-J_u(x,y)<0.$$
Therefore,
the integrand on the right-hand side of \eqref{eq:detailed-cross-limit},
apart from the factor $-2$, is strictly
positive, whenever
\[
x\in\{u=v\}\cap\{\eta>0\},
\qquad y\in\{u<v\}.
\]
Consequently, if $|\{u<v\}|>0$, to guarantee \eqref{eq:detailed-cross-limit}, we must have
\[
|\{u=v\}\cap\{\eta>0\}|=0
\]
for every nonnegative $\eta\in C_c^\infty(\Omega)$.

Now choose a countable covering
$\Omega=\bigcup_{j=1}^\infty B_j$,
where $B_j\Subset\Omega$, and take
nonnegative $\eta_j\in C_c^\infty(\Omega)$
such that $\eta_j>0$ on $B_j$.
It follows that
\[
|\{u=v\}\cap\Omega|
\le\sum_{j=1}^\infty
|\{u=v\}\cap\{\eta_j>0\}|=0.
\]
This gives \eqref{s3:measure-zero} and completes the proof.
\end{proof}

\section{Strong comparison principle for fractional $p$-harmonic functions}\label{sec:remote}
{ In this section, we prove Theorem~\ref{cor:homogeneous-solutions}. Throughout this section, let $n\ge1$, $0<s<1$ and $1<p<\infty$, and let $\Omega\subset\mathbb R^n$ be an open set. Unless otherwise specified, we always assume that $u<v$ almost everywhere in $\Omega$ and $(-\Delta_p)^s u\le(-\Delta_p)^s v$ weakly in $\Omega$ and 
$u, v$ satisfy  \eqref{eq:profiles}, i.e.,
\[
 u,v\in C(\Omega)\cap W^{s,p}_{\mathrm{loc}}(\Omega)
 \cap L_{sp}^{p-1}(\mathbb R^n), \qquad
 u\le v\quad\text{a.e. in }\mathbb R^n.
\]

Then by the above assumptions,  }there exists a point
$x_1\in\Omega$ such that $v(x_1)>u(x_1)$. By the continuity of $u$ and $v$, there are
$\rho,\delta>0$ such that
\[
 \overline{B_\rho(x_1)}\subset\Omega\qquad\text{and}\qquad
 v-u\ge\delta\quad\text{on }\overline{B_\rho(x_1)}.
\]
Let  $E:=\overline{B_\rho(x_1)}$. Then $E$ is compact. Since $u$ and $v$ are
continuous on  $E$, we have
\[
 M:=\max_{y\in E}\bigl(|u(y)|+|v(y)|\bigr)<\infty.
\]
Therefore, we obtain a set $E$ and  constants $\delta, M$ such that
\begin{equation}\label{s3:gap-set}
\begin{gathered}
 E=\overline{B_\rho(x_1)}\Subset\Omega,\qquad |E|>0,\\
 v(y)-u(y)\ge\delta>0,\qquad
 |u(y)|+|v(y)|\le M\quad\text{for every }y\in E.
\end{gathered}
\end{equation}

\begin{lemma}\label{s3:remote}
Let $m\ge1$, $q>0$ and $0<\varepsilon\le1$. Assume $\{u=v\}\cap \Omega\neq \emptyset$ and let
$E,\delta,M$ be fixed as in \eqref{s3:gap-set}. Let
$0\le\eta\le1$ in $C_c^\infty(\Omega)$ with
$\operatorname{dist}(\operatorname{supp}\eta,E)>0$. Set
\[
 \phi_\varepsilon(x)=\frac{\eta(x)^m}
 {(v(x)-u(x)+\varepsilon)^q}.
\]
There exists a constant $\kappa>0$, independent of $\varepsilon$, such that
\begin{equation}\label{s3:remote-estimate}
\begin{aligned}
&\int_{\{v-u\le\delta/2\}}
 \phi_\varepsilon(x)\,dx\le\kappa\int_{\mathbb R^n}\int_{\mathbb R^n}
 \Bigl\{\bigl(J_v(x,y)-J_u(x,y)\bigr)\bigl(\phi_\varepsilon(x)-\phi_\varepsilon(y)\bigr)
 \Bigr\}^{+}\frac{dy\,dx}{|x-y|^{n+sp}}.
\end{aligned}
\end{equation}
\end{lemma}

\begin{proof}
 By Lemma~\ref{s2:inverse-tests}, we know that $\phi_\varepsilon$ is an admissible test function for Definition~\ref{def:joint-order}. Hence \eqref{eq:joint-flux} implies
\begin{equation}\label{eq:joint-flux-41}
	\int_{\mathbb R^n}\int_{\mathbb R^n}
	\frac{\bigl(J_v(x,y)-J_u(x,y)\bigr)\bigl(\phi_\varepsilon(x)-\phi_\varepsilon(y)\bigr)}{|x-y|^{n+sp}}\,dy\,dx \ge 0.
\end{equation}
This means that the integral of the positive part is greater than or equal to the integral of the negative part. Therefore, to prove \eqref{s3:remote-estimate}, it suffices to show that there exists a constant $\kappa>0$, independent of $\varepsilon$, such that
\begin{equation}\label{s40:negative-lem}
\int_{\{v-u\le\delta/2\}}
\phi_\varepsilon(x)\,dx\le\kappa\int_{\mathbb R^n}\int_{\mathbb R^n}
\Bigl\{\bigl(J_v(x,y)-J_u(x,y)\bigr)\bigl(\phi_\varepsilon(x)-\phi_\varepsilon(y)\bigr)
\Bigr\}^{-}\frac{dy\,dx}{|x-y|^{n+sp}}.
\end{equation}

Since $u$ and $v$ are continuous on $\Omega$, there exists a constant $H\geq 0$ such that
\[
 |u(x)|+|v(x)|\le H\qquad\text{for all } x\in\operatorname{supp}\eta.
\]
Therefore, for every $x\in\operatorname{supp}\eta$ and every $y\in E$, we have
\[
 |u(x)-u(y)|\le H+M,\qquad |v(x)-v(y)|\le H+M.
\]
If  $v(x)-u(x)\le\delta/2$, by the fact $v(y)-u(y)\geq \delta$, we have
\[
 (u(x)-u(y))-(v(x)-v(y))
 =(v(y)-u(y))-(v(x)-u(x))\ge\delta/2.
\]
Moreover, the function
$(A,B)\mapsto |A|^{p-2}A-|B|^{p-2}B$ is continuous
and strictly positive on the compact set
\[
\bigl\{(A,B)\in[-H-M,H+M]^2:A-B\ge\delta/2\bigr\}.
\]
Hence, there exists a constant  $\mu>0$, depending only on $p$, $\delta$, $H$ and $M$, such that for every pair $(x, y)\in \bigl(\operatorname{supp}\eta\cap\{v-u\le\delta/2\}\bigr)\times E$, we have
\begin{equation}\label{s40:sign-J}
J_v(x,y)-J_u(x,y)\le-\mu.
\end{equation}

Because $\operatorname{dist}(\operatorname{supp}\eta,E)>0$, we have $\eta=0$ on $E$. Combining this with \eqref{s40:sign-J} gives that  for every pair $(x, y)\in \bigl(\operatorname{supp}\eta\cap\{v-u\le\delta/2\}\bigr)\times E$,
\[\bigl(J_v(x,y)-J_u(x,y)\bigr)\bigl(\phi_\varepsilon(x)-\phi_\varepsilon(y)\bigr)=\bigl(J_v(x,y)-J_u(x,y)\bigr)\phi_\varepsilon(x){\leq-\mu\phi_\varepsilon(x)\leq0}.\]
 Consequently, we obtain
\begin{equation}\label{s40:negative}
	\begin{aligned}
 	&\int_{\mathbb R^n}\int_{\mathbb R^n}
 	\Bigl\{\bigl(J_v(x,y)-J_u(x,y)\bigr)\bigl(\phi_\varepsilon(x)-\phi_\varepsilon(y)\bigr)
 	\Bigr\}^{-}\frac{dy\,dx}{|x-y|^{n+sp}}\\
 	&\qquad\ge\mu\int_{\operatorname{supp}\eta\cap\{v-u\le\delta/2\}}
 	\phi_\varepsilon(x)\left(\int_E\frac{dy}{|x-y|^{n+sp}}\right)dx
 	\end{aligned}
\end{equation}
Let $D:=\sup\{|x-y|: x\in\operatorname{supp}\eta,\,y\in E\}$. Then for every $x\in \operatorname{supp}\eta$, we get
\[
 \int_E\frac{dy}{|x-y|^{n+sp}}
 \ge\frac{|E|}{{D}^{n+sp}}.
\]
Substituting this estimate into \eqref{s40:negative} and using the fact  $\supp\phi_\varepsilon=\supp \eta$ yields 
\begin{align*}
&\int_{\{v-u\le\delta/2\}}
\phi_{\varepsilon}(x)\,dx\leq \frac{{D}^{n+sp}}{\mu|E|}\int_{\mathbb R^n}\int_{\mathbb R^n}
\Bigl\{\bigl(J_v(x,y)-J_u(x,y)\bigr)\bigl(\phi_\varepsilon(x)-\phi_\varepsilon(y)\bigr)
\Bigr\}^{-}\frac{dy\,dx}{|x-y|^{n+sp}}.
\end{align*}
Thus, taking
$\kappa={D}^{n+sp}/(\mu |E|)$ which is clearly independent of $\varepsilon$,  we obtain \eqref{s40:negative-lem}. This completes the proof.
\end{proof}

Assume that $u<v$ almost everywhere in $\Omega$, and let
$E,\delta,M$ be fixed as in \eqref{s3:gap-set}. 
If $x_0\in\Omega$ with
$v(x_0)=u(x_0)$,  since $E$ is compact and $v-u\ge\delta>0$ on $E$, we have
$x_0\notin E$ and $\operatorname{dist}(x_0,E)>0$. By the continuity of $u$ and $v$ at $x_0$, there exists  $0<r_0=r(x_0)<\operatorname{dist}(x_0,E)/3$ such that
\begin{equation}\label{s3:contact-ball}
 \overline{B_{3r_{0}}(x_0)}\subset\Omega,\qquad
 0\le v-u<\frac{\delta}{2}
 \quad\text{on }\overline{B_{3r_0}(x_0)}.
\end{equation}

In what follows, we show that the function $(v-u)^{-q}$ is locally integrable in $\Omega$ for all finite $q>0$. This will play a key  role in the proof of { Theorem~\ref{cor:homogeneous-solutions}}. To this end, we split the arguments into two cases: the subquadratic range $1<p\leq 2$ and the superquadratic range $2<p<\infty$.

\subsection{The subquadratic range} Let $1<p\leq 2$.  By \eqref{s2:scalar-sub}, we have
\begin{equation}\label{s41:fun-ineq}
{\bigl|}J_v(x,y)-J_u(x,y){\bigr|}
\le2^{2-p}{\bigl|}(v(x)-u(x))-(v(y)-u(y)){\bigr|}^{p-1}.
\end{equation}
\begin{proposition}\label{s3:subquadratic}
Let $1<p\leq 2$. Then
\begin{equation}\label{s3:moments}
 (v-u)^{-q}\in L^1_{\mathrm{loc}}(\Omega)
 \qquad\text{for {every} }q>0.
\end{equation}
\end{proposition}

\begin{proof}
If ${u(x)<v(x)}$ for all $x\in \Omega$, by the continuity of $u$ and $v$, for any compact set $K\subset \Omega$,  $v-u$ has a positive lower bound on $K$. Then $(v-u)^{-q}\in L^1_{\rm loc}(\Omega)$ for {every} $q>0$. 	Therefore, we may assume that the set $\{x\in \Omega: u(x)=v(x)\}$ is not empty.

To prove that $(v-u)^{-q}$ is locally integrable in $\Omega$ for {every} $q>0$, it suffices to show that 
	\begin{equation}\label{s41:j-integrable}
		(v-u)^{-j(p-1)}\in L^1_{\mathrm{loc}}(\Omega)
		\qquad\text{for every integer } j\geq 1.
	\end{equation} 
	Indeed, for any finite $q>0$, choose an integer $j\geq 1$ with $j(p-1)\geq q$. Then
	\[
	(v-u)^{-q}\le1+(v-u)^{-j(p-1)}.
	\]
To verify this inequality, note that if $v-u\geq 1$, then $(v-u)^{-q}\le1$, while if $v-u<1$, then $(v-u)^{-q}\leq (v-u)^{-j(p-1)}$. Therefore, if \eqref{s41:j-integrable} holds, then $1+(v-u)^{-j(p-1)}\in  L^1_{\mathrm{loc}}(\Omega)$, and hence  \eqref{s3:moments} holds.

We now prove \eqref{s41:j-integrable} by induction. More precisely, we establish the following induction step: for every integer $j\ge1$,
\begin{equation}\label{s41:induction}
	 (v-u)^{-(j-1)(p-1)}\in L^1_{\mathrm{loc}}(\Omega)
	\quad\Longrightarrow\quad(v-u)^{-j(p-1)}\in L^1_{\mathrm{loc}}(\Omega).
\end{equation}
Having proved \eqref{s41:induction}, we argue as follows. For $j=1$, the left-hand side of \eqref{s41:induction} is $(v-u)^0\equiv 1\in L^1_{\mathrm{loc}}(\Omega)$, so \eqref{s41:j-integrable} holds for $j=1$. Applying \eqref{s41:induction} successively for $j=2,3,\dots$, we obtain \eqref{s41:j-integrable} for every integer $j\geq 1$.


Fix $x_0\in\Omega$ with $v(x_0)=u(x_0)$, and take
$r_0>0$ as in \eqref{s3:contact-ball}. Choose
$0\le\eta\le1$ in $C_c^\infty(B_{2r_0}(x_0))$ with
$\eta=1$ on $B_{r_0}(x_0)$. For $0<\varepsilon\leq 1$, define
\[
 \phi_\varepsilon(x)
 =\frac{\eta(x)^p}{(v(x)-u(x)+\varepsilon)^\alpha}, \qquad \alpha\geq p-1.
\]
Then it follows from Lemma~\ref{s2:inverse-tests} that $\phi_\varepsilon$ is an admissible test function for Definition~\ref{def:joint-order}.

Consider a pair $(x,y)\in \mathbb R^n\times\mathbb R^n$ such that
\begin{equation}\label{s41:positive}
\bigl(J_v(x,y)-J_u(x,y)\bigr)\bigl(\phi_\varepsilon(x)-\phi_\varepsilon(y)\bigr)>0.
\end{equation}
By \eqref{s2:sign}, $J_v(x,y)-J_u(x,y)$ vanishes if and only if $v(x)-u(x)=v(y)-u(y)$. Hence \eqref{s41:positive} forces $v(x)-u(x)\not=v(y)-u(y)$. Since the product in \eqref{s41:positive} is symmetric on interchanging $x$ and $y$, it is enough to consider $v(x)-u(x)>v(y)-u(y)$. By using \eqref{s2:sign} again, $J_v(x,y)-J_u(x,y)$ is positive, and hence
$\phi_\varepsilon(x)>\phi_\varepsilon(y)$. This forces $\eta(x)>\eta(y)\geq 0$ and therefore  $x\in\operatorname{supp}\eta$. 

 A direct computation gives
\begin{equation*}\label{eq:detailed-sub-test-difference}
\begin{aligned}
&\phi_\varepsilon(x)-\phi_\varepsilon(y)=\eta(x)^p(v(x)-u(x)+\varepsilon)^{-\alpha}
 \left[1-
 \left(\frac{\eta(y)}{\eta(x)}\right)^p
 \left(\frac{v(x)-u(x)+\varepsilon}
 {v(y)-u(y)+\varepsilon}\right)^\alpha\right]>0.
\end{aligned}
\end{equation*}
This, together with  \eqref{s41:fun-ineq}, gives
\begin{align*}
&\bigl(J_v(x,y)-J_u(x,y)\bigr)\bigl(\phi_\varepsilon(x)-\phi_\varepsilon(y)\bigr)\notag\\
&\qquad\le2^{2-p}(v(x)-u(x)+\varepsilon)^{p-1-\alpha}\eta(x)^p
 \left(1-\frac{v(y)-u(y)+\varepsilon}
 {v(x)-u(x)+\varepsilon}\right)^{p-1}\notag\\
&\qquad\qquad\times\left[1-
 \left(\frac{\eta(y)}{\eta(x)}\right)^p
 \left(\frac{v(x)-u(x)+\varepsilon}
 {v(y)-u(y)+\varepsilon}\right)^\alpha\right]
\end{align*}
Then it follows {from} Lemma~\ref{s2:cutoff-scalar}
with $m=p$ and $q=\alpha$ that
\begin{equation}\label{eq:subquadratic-cutoff}
	\bigl(J_v(x,y)-J_u(x,y)\bigr)\bigl(\phi_\varepsilon(x)-\phi_\varepsilon(y)\bigr)\leq C_{p,\alpha}(v(x)-u(x)+\varepsilon)^{-(\alpha-p+1)}
	|\eta(x)-\eta(y)|^p,
\end{equation}
where $C_{p,\alpha}=2^{2-p}p\max\{1,p/\alpha\}^{p-1}$.

Multiply both sides of \eqref{eq:subquadratic-cutoff}
by $|x-y|^{-n-sp}$ and integrate over the pairs $(x, y)$ satisfying \eqref{s41:positive}. By recalling that \eqref{s41:positive} and  $v(x)-u(x)>v(y)-u(y)$ forces $x\in \supp \eta$, it follows from the symmetry on interchanging $x$ and $y$ that
\begin{equation}\label{eq:detailed-sub-positive}
\begin{aligned}
&\int_{\mathbb R^n}\int_{\mathbb R^n}
 \Bigl\{\bigl(J_v(x,y)-J_u(x,y)\bigr)\bigl(\phi_\varepsilon(x)-\phi_\varepsilon(y)\bigr)
 \Bigr\}^{+}\frac{dy\,dx}{|x-y|^{n+sp}}\\
&\qquad\le2C_{p,\alpha}\int_{\operatorname{supp}\eta}
 (v(x)-u(x)+\varepsilon)^{-(\alpha-p+1)}
 \left(\int_{\mathbb R^n}
 \frac{|\eta(x)-\eta(y)|^p}{|x-y|^{n+sp}}\,dy\right)dx.
\end{aligned}
\end{equation}
Since 
$|\eta(x)-\eta(y)|\le\|\nabla\eta\|_\infty|x-y|$ for
$|x-y|<1$ and $|\eta(x)-\eta(y)|\le2\|\eta\|_\infty$
everywhere, a change to polar coordinates yields 
\begin{align*}
\int_{\mathbb R^n}\frac{|\eta(x)-\eta(y)|^p}{|x-y|^{n+sp}}\,dy
&=\int_{B(x, 1)}\frac{|\eta(x)-\eta(y)|^p}{|x-y|^{n+sp}}\,dy+\int_{\mathbb R^n\setminus B(x, 1)}\frac{|\eta(x)-\eta(y)|^p}{|x-y|^{n+sp}}\,dy\\
&\le|\mathbb S^{n-1}|\|\nabla\eta\|_\infty^p
 \int_0^1t^{p-sp-1}\,dt+|\mathbb S^{n-1}|(2\|\eta\|_\infty)^p
 \int_1^\infty t^{-sp-1}\,dt\\
&=|\mathbb S^{n-1}|\left(
 \frac{\|\nabla\eta\|_\infty^p}{p(1-s)}
 +\frac{2^p\|\eta\|_\infty^p}{sp}\right).
\end{align*}
Substituting this bound into \eqref{eq:detailed-sub-positive} yields
\begin{equation}\label{eq:detailed-sub-uniform}
\begin{aligned}
&\int_{\mathbb R^n}\int_{\mathbb R^n}
 \Bigl\{\bigl(J_v(x,y)-J_u(x,y)\bigr)\bigl(\phi_\varepsilon(x)-\phi_\varepsilon(y)\bigr)
 \Bigr\}^{+}\frac{dy\,dx}{|x-y|^{n+sp}}\\
&\qquad\le C_{{n},s,p,\alpha,\eta}
 \int_{\operatorname{supp}\eta}
 (v(x)-u(x)+\varepsilon)^{-(\alpha-p+1)}\,dx.
\end{aligned}
\end{equation}

Now we are ready to prove \eqref{s41:induction}.  Assume 
\begin{equation}\label{s41:ass-integrable}
	(v-u)^{-(j-1)(p-1)}\in L^1_{\mathrm{loc}}(\Omega).
\end{equation}
Taking $\alpha=j(p-1)$ in \eqref{eq:detailed-sub-uniform} and using 
$$(v-u+\varepsilon)^{-(j-1)(p-1)}\leq (v-u)^{-(j-1)(p-1)},$$ we obtain a constant $C>0$, independent of $\varepsilon$, such that
\begin{equation}\label{s41:gamma=1}
\int_{\mathbb R^n}\int_{\mathbb R^n}
\Bigl\{\bigl(J_v(x,y)-J_u(x,y)\bigr)\bigl(\phi_\varepsilon(x)-\phi_\varepsilon(y)\bigr)
\Bigr\}^{+}\frac{dy\,dx}{|x-y|^{n+sp}}\leq  C.
\end{equation}

Since \eqref{s3:contact-ball} gives that $v-u<\delta/2$ on $\operatorname{supp}\eta$,
Lemma~\ref{s3:remote} and the above inequality  yield 
\[
\int_{\mathbb R^n}\frac{\eta(x)^p}{
 (v(x)-u(x)+\varepsilon)^{j(p-1)}}\,dx\leq \int_{\{v-u<\delta/2\}} \frac{\eta(x)^p}{
 (v(x)-u(x)+\varepsilon)^{j(p-1)}}\,dx\le  \kappa C,
\]
Here $\kappa$ is the constant in Lemma~\ref{s3:remote}, which is independent of $\varepsilon$. 
Because $\eta=1$ on
$B_{r_0}(x_0)$, it follows that
\[
 \sup_{0<\varepsilon\le1}
 \int_{B_{r_0}(x_0)}(v(x)-u(x)+\varepsilon)^{-j(p-1)}\,dx
 \le \kappa C.
\]
As $\varepsilon\downarrow0$, $(v(x)-u(x)+\varepsilon)^{-j(p-1)}$ increases pointwise to
$(v-u)^{-j(p-1)}$. Hence the monotone
convergence theorem yields
\[
 \int_{B_{r_0}(x_0)}(v(x)-u(x))^{-j(p-1)}\,dx\le \kappa C<\infty.
\]

This shows that $x_0$ has a neighborhood where $(v-u)^{-j(p-1)}$ is integrable, and hence every point of {the} set $\{x\in \Omega: u(x)=v(x)\}$ has a neighborhood where $(v-u)^{-j(p-1)}$ is integrable. On the other hand,  at a point $z'\in \Omega$ with $v(z')>u(z')$, the continuity of $u$ and $v$ supplies a ball on which
$v-u\ge(v(z')-u(z'))/2$. Then
$(v-u)^{-j(p-1)}\le(2/(v(z')-u(z')))^{j(p-1)}$ on this ball, and hence {is} integrable on it. Thus every point of $\Omega$
has a neighborhood where $(v-u)^{-j(p-1)}$ is integrable. A standard finite covering argument for compact sets implies  
\begin{equation}\label{s41:j=1-inte}
(v-u)^{-j(p-1)}\in L_{\rm loc}^{1}(\Omega).
\end{equation}
This proves \eqref{s41:induction} and completes the proof.
\end{proof}

\subsection{The superquadratic range}
Let $2<p<\infty$. By \eqref{s2:sign}, we have
\begin{equation}\label{s3:coefficient}
\begin{aligned}
&\bigl(J_v(x,y)-J_u(x,y)\bigr)\bigl((v(x)-u(x))-(v(y)-u(y))\bigr)\ge0.
\end{aligned}
\end{equation}
Moreover, \eqref{s2:scalar-super} gives the estimate
\begin{equation}\label{s42:fun-ineq}
\bigl|J_v(x,y)-J_u(x,y)\bigr|
\le C_p\bigl(|u(x)-u(y)|+|v(x)-v(y)|\bigr)^{p-2}
\bigl|(v(x)-u(x))-(v(y)-u(y))\bigr|.
\end{equation}

\begin{lemma}\label{s3:weighted-density}
Let $2<p<\infty$. Suppose
$u,v\in C^{0,\gamma}_{\mathrm{loc}}(\Omega)$, where $0<\gamma<1$
and
\begin{equation}\label{s3:holder-condition}
 \gamma(p-2)>sp-2.
\end{equation}
Then for every $\eta\in C_c^\infty(\Omega)$, we have
\begin{equation}\label{s42:lem-0}
 \sup_{x\in\operatorname{supp}\eta}
 \int_{\mathbb R^n}
 \bigl(|u(x)-u(y)|+|v(x)-v(y)|\bigr)^{p-2}
 \frac{|\eta(x)-\eta(y)|^2}{|x-y|^{n+sp}}\,dy<\infty.
\end{equation}
\end{lemma}

\begin{proof}
Choose $\rho>0$ such that
\[
K_\rho:= \{z:\operatorname{dist}(z,\operatorname{supp}\eta)\le2\rho\}
 \Subset \Omega.
\]
Since $u, v \in C^{0,\gamma}_{\mathrm{loc}}(\Omega)$ and $K_\rho$ is compact, there exists a constant $H>0$ such that for $x\in\operatorname{supp}\eta$ and $|x-y|<\rho$, 
\[
 |u(x)-u(y)|\le H|x-y|^\gamma\quad \text{and} \quad |v(x)-v(y)|\le H|x-y|^\gamma.
\]
Therefore, for $x\in\operatorname{supp}\eta$ and $|x-y|<\rho$, we have
\[
|u(x)-u(y)|+ |v(x)-v(y)|\leq 2H|x-y|^\gamma.
\]
Because $|\eta(x)-\eta(y)|\le\|\nabla\eta\|_\infty|x-y|$ and \eqref{s3:holder-condition},
 for $x\in \operatorname{supp}\eta$, we obtain
 \begin{equation}\label{s42:lem-1}
\begin{aligned}
&\int_{|x-y|<\rho}
 \bigl(|u(x)-u(y)|+|v(x)-v(y)|\bigr)^{p-2}
 \frac{|\eta(x)-\eta(y)|^2}{|x-y|^{n+sp}}\,dy\\
&\qquad\le(2H)^{p-2}\|\nabla\eta\|_\infty^2
 \int_{|x-y|<\rho}|x-y|^{\gamma(p-2)+2-n-sp}\,dy\\
&\qquad=(2H)^{p-2}\|\nabla\eta\|_\infty^2|\mathbb S^{n-1}|
 \int_0^\rho r^{\gamma(p-2)+1-sp}\,dr\\
&\qquad=\frac{(2H)^{p-2}\|\nabla\eta\|_\infty^2
 |\mathbb S^{n-1}|\rho^{\gamma(p-2)+2-sp}}
 {\gamma(p-2)+2-sp}<\infty.
\end{aligned}
\end{equation}

On the other hand, since $u, v$ are continuous and $\operatorname{supp}\eta$ is compact, there {exist} constants $M,R>0$ such that for all $x\in \operatorname{supp}\eta$, 
$$|x|\leq R\quad \text{and}\quad |u(x)|+|v(x)|\leq M.$$ 
Since $p>2$, the triangle inequality gives
\begin{align}
 \bigl(|u(x)-u(y)|+|v(x)-v(y)|\bigr)^{p-2}
 &\leq (M+|u(y)|+|v(y)|)^{p-2}\notag\\
  &\leq C_{p,M}\bigl(1+|u(y)|^{p-2}+|v(y)|^{p-2}\bigr).\label{s42:upper-u+v}
\end{align}
Moreover, for $x\in\operatorname{supp}\eta$ and $|x-y|\ge\rho$, we have
\[
1+|y|\le1+|x|+|x-y| \le\left(1+\frac{1+R}{\rho}\right)|x-y|,
\]
which gives
\begin{equation}\label{s42:bounde-lower}
 |x-y|^{-n-sp}\le C_{\rho, {R}, n, s, p}(1+|y|)^{-n-sp}.
\end{equation}
Since $p>2$, the inequality $t^{p-2}\le1+t^{p-1}$ holds for
all $t\ge0$, by considering $t\le1$ and $t\ge1$ separately.
Moreover, $|\eta(x)-\eta(y)|\leq 2\|\eta\|_\infty$. Combining this with \eqref{s42:upper-u+v} and \eqref{s42:bounde-lower},  for $x\in \operatorname{supp}\eta$,  we get
\begin{equation}\label{s42:lem-2}
\begin{aligned}
&\int_{|x-y|\ge\rho}
 \bigl(|u(x)-u(y)|+|v(x)-v(y)|\bigr)^{p-2}
 \frac{|\eta(x)-\eta(y)|^2}{|x-y|^{n+sp}}\,dy\\
&\qquad\le 4\|\eta\|_\infty^2C_{p, M}C_{\rho, {R}, n, s, p}\int_{\mathbb R^n}
 \frac{1+|u(y)|^{p-2}+|v(y)|^{p-2}}
 {(1+|y|)^{n+sp}}\,dy\\
 &\qquad\le 4\|\eta\|_\infty^2C_{p, M}C_{\rho, {R}, n, s, p}\int_{\mathbb R^n}
 \frac{3+|u(y)|^{p-1}+|v(y)|^{p-1}}
 {(1+|y|)^{n+sp}}\,dy<\infty.
\end{aligned}
\end{equation}
The last integral is finite, because $u, v\in L^{p-1}_{sp}(\mathbb R^n)$ and  $(1+|y|)^{-n-sp}$ is integrable on $\mathbb R^n$. 

Combining \eqref{s42:lem-1} with \eqref{s42:lem-2} and  taking the supremum over $x\in\operatorname{supp}\eta$ proves \eqref{s42:lem-0}. This completes the proof.
\end{proof}

\begin{proposition}\label{s3:superquadratic}
Let $2<p<\infty$. Under the assumptions of Lemma~\ref{s3:weighted-density},  we have \eqref{s3:moments}, i.e., 
\begin{equation*}
	(v-u)^{-q}\in L^1_{\mathrm{loc}}(\Omega)
	\qquad\text{for every }q>0.
\end{equation*}
\end{proposition}

\begin{proof}
	By an argument analogous  to that in the proof of Proposition~\ref{s3:subquadratic},  we may assume that the set $\{x\in \Omega: u(x)=v(x)\}$ is not empty, and it suffices to show  that 
	\begin{equation}\label{s42:j-integrable}
		(v-u)^{-j}\in L^1_{\mathrm{loc}}(\Omega)
		\qquad\text{for every integer } j\geq 1.
	\end{equation} 
Moreover, by the same induction argument, we only need to establish the following induction step: for every $j\geq 1$,
\begin{equation}\label{s42:induction}
(v-u)^{-(j-1)}\in L^1_{\mathrm{loc}}(\Omega)
\quad\Longrightarrow\quad(v-u)^{-j}\in L^1_{\mathrm{loc}}(\Omega).
\end{equation}

Fix $x_0\in\Omega$ with $v(x_0)=u(x_0)$, and take
$r_0>0$ as in \eqref{s3:contact-ball}.
Choose $0\le\eta\le1$ in $C_c^\infty(B_{2r_0}(x_0))$ with
$\eta=1$ on $B_{r_0}(x_0)$.  Define
\[
 \phi_\varepsilon(x)=
 \frac{\eta(x)^2}{(v(x)-u(x)+\varepsilon)^j},
 \qquad0<\varepsilon\le1.
\]
Then it follows from Lemma~\ref{s2:inverse-tests} that $\phi_\varepsilon$ is an admissible test function for Definition~\ref{def:joint-order}.

For a pair $(x,y)\in \mathbb R^n\times\mathbb R^n$ satisfying \eqref{s41:positive}, by symmetry we may assume that $v(x)-u(x)>v(y)-u(y)$. Repeating the arguments from \eqref{s41:positive} to \eqref{eq:detailed-sub-positive}, with \eqref{s41:fun-ineq} replaced by \eqref{s42:fun-ineq}, yields
\begin{align*}
&\bigl(J_v(x,y)-J_u(x,y)\bigr)\bigl(\phi_\varepsilon(x)-\phi_\varepsilon(y)\bigr)\\
&\qquad\le C_p\bigl(|u(x)-u(y)|+|v(x)-v(y)|\bigr)^{p-2}
 (v(x)-u(x)+\varepsilon)^{-(j-1)}\eta(x)^2\\
&\qquad\qquad\times\left(1-\frac{v(y)-u(y)+\varepsilon}
 {v(x)-u(x)+\varepsilon}\right)
 \left[1-\left(\frac{\eta(y)}{\eta(x)}\right)^2
 \left(\frac{v(x)-u(x)+\varepsilon}
 {v(y)-u(y)+\varepsilon}\right)^j\right]\\
&\qquad\le C_{p,j}\bigl(|u(x)-u(y)|+|v(x)-v(y)|\bigr)^{p-2}
 (v(x)-u(x)+\varepsilon)^{-(j-1)}|\eta(x)-\eta(y)|^2.
\end{align*}
The last inequality follows from Lemma~\ref{s2:cutoff-scalar} with $m=2$ and $q=j$. 

Similarly to \eqref{eq:detailed-sub-positive}, we obtain 
\begin{align*}
&\int_{\mathbb R^n}\int_{\mathbb R^n}
 \Bigl\{\bigl(J_v(x,y)-J_u(x,y)\bigr)\bigl(\phi_\varepsilon(x)-\phi_\varepsilon(y)\bigr)
 \Bigr\}^{+}\frac{dy\,dx}{|x-y|^{n+sp}}\\
&\qquad\le 2C_{p,j}\int_{\operatorname{supp}\eta}
 (v(x)-u(x)+\varepsilon)^{-(j-1)}\\
&\qquad\qquad\times\left(\int_{\mathbb R^n}
 \bigl(|u(x)-u(y)|+|v(x)-v(y)|\bigr)^{p-2}
 \frac{|\eta(x)-\eta(y)|^2}{|x-y|^{n+sp}}\,dy\right)dx.
\end{align*}
By Lemma~\ref{s3:weighted-density}, there exists a constant $C>0$, independent of $\varepsilon$, such that
\begin{align*}
&\int_{\mathbb R^n}\int_{\mathbb R^n}
\Bigl\{\bigl(J_v(x,y)-J_u(x,y)\bigr)\bigl(\phi_\varepsilon(x)-\phi_\varepsilon(y)\bigr)
\Bigr\}^{+}\frac{dy\,dx}{|x-y|^{n+sp}}\\
&\qquad\qquad\leq C\int_{\operatorname{supp}\eta}
(v(x)-u(x)+\varepsilon)^{-(j-1)}\, dx.
\end{align*}

With this inequality in hand, \eqref{s42:induction} follows by repeating the arguments from \eqref{s41:ass-integrable} to \eqref{s41:j=1-inte}, with the corresponding adjustments. This completes the proof.
%
\end{proof}

\subsection{Proof of Theorem \ref{cor:homogeneous-solutions}}


\begin{lemma}\label{s4:contact-moment}
Let $x_0\in \Omega$ with $u(x_0)=v(x_0)$ and $U\subset\Omega$ be a neighborhood of $x_0$.   Suppose 
\begin{equation}\label{s43:holder}
v(x)-u(x)\le C|x-x_0|^\gamma, \qquad \forall\  x\in U,
\end{equation}
for some $C>0$ and $\gamma>0$. Then $(v-u)^{-q}$ is not integrable on any ball $B_r(x_0)\subset U$
 whenever $q\gamma\ge n$.
\end{lemma}

\begin{proof}
For any ball $B_r(x_0)\subset U$, the condition \eqref{s43:holder}
holds for all $x\in B_r(x_0)$.  Therefore, for a.e. $x\in B_r(x_0)$, we have
\[
 \bigl({v(x)-u(x)}\bigr)^{-q}\ge C^{-q}|x-x_0|^{-q\gamma}.
\]
Integrating over $B_r(x_0)$ and using the polar coordinate formula yields
\begin{align*}
\int_{B_r(x_0)}\bigl({v(x)-u(x)}\bigr)^{-q}\,dx
&\ge C^{-q}\int_{B_r(x_0)}|x-x_0|^{-q\gamma}\,dx=C^{-q}|\mathbb S^{n-1}|\int_0^r
 t^{n-1-q\gamma}\,dt.
\end{align*}
If $q\gamma\geq n$, the right-hand side integral is infinite, and hence $(v-u)^{-q}$ is not integrable on $B_{r}(x_0)$. This completes the proof.
\end{proof}
Now, we are ready to prove Theorem \ref{cor:homogeneous-solutions}.
\begin{proof}[Proof of Theorem \ref{cor:homogeneous-solutions}]
Let $x_0\in\Omega$ be the point in the hypothesis such that $u(x_0)=v(x_0)$. Suppose, for a contradiction, that $u$ and $v$ do not coincide almost everywhere in $\mathbb R^n$.

Since $u, v\in W^{s,p}_{\mathrm{loc}}(\Omega)
\cap L_{sp}^{p-1}(\mathbb R^n)$ are fractional $p$-harmonic functions in $\Omega$, we obtain from Lemma~\ref{s2:regularity} that both $u$ and $v$ are continuous in $\Omega$. Hence
\[u,v\in C(\Omega)\cap W^{s,p}_{\mathrm{loc}}(\Omega)
\cap L_{sp}^{p-1}(\mathbb R^n).\]
Moreover, by Remark~\ref{s2:sub-super-}, we have $(-\Delta_p)^s u\le(-\Delta_p)^s v$ weakly in $\Omega$ in the sense of Definition~\ref{def:joint-order}. Therefore, Proposition~\ref{thm:general-weak} gives
\[
 u<v\quad\text{a.e. in }\Omega.
\]
 Thus $u$ and $v$ satisfy the standing assumptions at the beginning of this section. We now distinguish two cases.

{\bf The subquadratic case.} Let $1<p\leq 2$. By Proposition~\ref{s3:subquadratic}, we have
\begin{equation}\label{s3:moments-proof}
	(v-u)^{-q}\in L^1_{\mathrm{loc}}(\Omega)
	\qquad\text{for all finite }q>0.
\end{equation}
Choose a ball $B_r(x_0)\Subset \Omega$. It follows from Lemma~\ref{s2:regularity} that there is a number $\gamma_0>0$ for
which both $u$ and $v$ belong to $C^{0,\gamma_0}(B_r(x_0))$. Therefore, there exist constants $H_u, H_v>0$ such that 
\begin{align*}
	0\le v(x)-u(x)
	&=\bigl(v(x)-v(x_0)\bigr)-\bigl(u(x)-u(x_0)\bigr)\le(H_u+H_v)|x-x_0|^{\gamma_0}
\end{align*}
for all $x\in B_r(x_0)$. By choosing $q_0>0$ with $q_0\gamma_0\geq n$, Lemma~\ref{s4:contact-moment} implies that $(v-u)^{-q_0}$ is not integrable on $B_r(x_0)$, which contradicts \eqref{s3:moments-proof}.

{\bf The superquadratic case.} Let $2<p<\infty$. Lemma~\ref{s2:regularity} implies that both $u$ and $v$ belong to $C^{0,\gamma}_{\mathrm{loc}}(\Omega)$ for every
\[
	0<\gamma<\min\left\{1,{sp}/{(p-1)}\right\}.
\]
Moreover, since Lemma~\ref{s4:compatible-exponents} supplies an exponent
\[
\max\{0,(sp-2)/(p-2)\}<\tilde\gamma
<\min\{1,sp/(p-1)\},
\]
both $u$ and $v$ belong to $C^{0,\widetilde\gamma}_{\mathrm{loc}}(\Omega)$  with $\widetilde\gamma$ satisfying \eqref{s3:holder-condition}. Then it follows from Proposition~\ref{s3:superquadratic} that \eqref{s3:moments-proof} holds. As in the subquadratic case, by choosing $q'>0$ with $q'\widetilde\gamma\geq n$, Lemma~\ref{s4:contact-moment} implies that $(v-u)^{-q'}$ is not integrable on some ball $B_r(x_0)\Subset\Omega$, which contradicts \eqref{s3:moments-proof}.

In both cases, we obtain a contradiction. Therefore, $u=v$ almost everywhere in $\mathbb R^n$. Since $u$ and $v$ are continuous in $\Omega$, it follows that $u=v$ pointwise in $\Omega$. This completes the proof.
\end{proof}

\section{Strong comparison between a weak subsolution and a supersolution}\label{s5:section}

In this section, we present the proof of Theorem~\ref{thm:main}.  Throughout this section, let $n\ge1$, $0<s<1$ and $1<p<\infty$, and let $\Omega\subset\mathbb R^n$ be an open set. We always assume that the functions $u$ and $v$ satisfy \eqref{eq:profiles}, i.e.,
\[
	u,v\in C(\Omega)\cap W^{s,p}_{\mathrm{loc}}(\Omega)
	\cap L_{sp}^{p-1}(\mathbb R^n),\qquad
	u\le v\quad\text{a.e. in }\mathbb R^n.
\]

We start with the following lemma.

\begin{lemma}\label{s5:replacement}
Let $n\ge1$, $0<s<1$ and $1<p<\infty$, and let $\Omega_0\Subset\Omega_1\Subset\Omega$ and 
$f\in L^\infty_{\mathrm{loc}}(\Omega)$. Suppose $u$ and $v$ are a weak subsolution and a weak supersolution of $(-\Delta_p)^s h=f$ in $\Omega$, respectively. 
Let $U\in X^{s, p}_{u}(\Omega_0, \Omega_1)$ (resp. $V\in X^{s, p}_{v}(\Omega_0, \Omega_1)$) be the unique  solution in Lemma~\ref{s2:dirichlet} with $g=u$ (resp. $g=v$). Then we have 
\begin{equation}\label{s5:sandwich}
u\le U\le V\le v\qquad\text{a.e.\ in }\mathbb R^n.
\end{equation}
\end{lemma}

\begin{proof}
	By Lemma~\ref{s2:dirichlet}, such functions $U$ and $V$ exist and, for every $\psi\in X^{s, p}_{0}(\Omega_0, \Omega_1)$, satisfy the following identity: 
\begin{equation}\label{s5:test}
	\int_{\mathbb R^n}\int_{\mathbb R^n}
	J_h(x,y)
	\frac{\psi(x)-\psi(y)}{|x-y|^{n+sp}}\,dy\,dx
	=\int_{\Omega_1}f\psi\,dx=\int_{\Omega}f\psi\,dx
\end{equation}
	for $h=U$ and $h=V$. The last equality follows because $\psi=0$ a.e. in $\mathbb R^n\setminus \Omega_0$.

We now compare $u$ with $U$. Since $u, U\in W^{s, p}(\Omega_1)\cap L_{sp}^{p-1}(\mathbb R^n)$, we know that both $u-U$ and $(u-U)^+$ belong to $W^{s, p}(\Omega_1)\cap L_{sp}^{p-1}(\mathbb R^n)$. 
Since $U\in X^{s, p}_{u}(\Omega_0, \Omega_1)$, $U=u$ a.e. in $\mathbb R^n\setminus \Omega_0$. Therefore, $(u-U)^+=0$  a.e. in $\mathbb R^n\setminus \Omega_0$, and hence $(u-U)^+\in X^{s, p}_{0}(\Omega_0, \Omega_1)$. Taking $h=U$ and $\psi=(u-U)^+$ in \eqref{s5:test} yields
$$	\int_{\mathbb R^n}\int_{\mathbb R^n}
J_U(x,y)
\frac{ (u(x)-U(x))^+-(u(y)-U(y))^+ }{|x-y|^{n+sp}}\,dy\,dx
=\int_{\Omega}f \cdot (u-U)^+\,dx.$$
By  $\Omega_0\Subset\Omega_1\Subset\Omega$ and \eqref{eq:embedding}, every function in $X_0^{s,p}(\Omega_0,\Omega_1)$ belongs to $W^{s,p}(\mathbb R^n)$ and has compact support in $\Omega$. Thus, by Remark~\ref{s2:individual-compact-tests}, we may use $(u-U)^+$ as a test function for the weak subsolution $u$ to obtain
$$	\int_{\mathbb R^n}\int_{\mathbb R^n}
J_u(x,y)
\frac{ (u(x)-U(x))^+-(u(y)-U(y))^+ }{|x-y|^{n+sp}}\,dy\,dx
\leq \int_{\Omega}f \cdot (u-U)^+\,dx.$$
Consequently,
\[
\int_{\mathbb R^n}\int_{\mathbb R^n}
\frac{\bigl(J_u(x,y)-J_U(x,y)\bigr)
\bigl[(u(x)-U(x))^+-(u(y)-U(y))^+\bigr]}{|x-y|^{n+sp}}\,dy\,dx\le0.
\]
By \eqref{eq:detailed-comparison-sign}, the integrand is
nonnegative, so the preceding integral equals zero. Consequently, $(u-U)^+=0$
almost everywhere in $\mathbb R^n$. Indeed, otherwise, the strictness in
\eqref{eq:detailed-comparison-sign} and the fact  $(u-U)^+=0$ a.e. in $\mathbb R^n\setminus\Omega_0$ would imply that  the preceding integral is strictly positive, a contradiction. Thus $u\le U$ 
almost everywhere in $\mathbb R^n$. The same argument regarding $v$ and $V$ yields that $V\le v$ almost everywhere in $\mathbb R^n$.

For the comparison of  $U$ and $V$, we first show that $(U-V)^+\in X^{s, p}_{0}(\Omega_0, \Omega_1)$. Since $u\leq v$ a.e. in $\mathbb R^n$, $U=u$ and $V=v$ a.e. in $\mathbb R^n\setminus \Omega_0$, we have 
$(U-V)^+=0$ a.e. in $\mathbb R^n\setminus \Omega_0$. Moreover, {since both $U$ and $V$ belong to $W^{s,p}(\Omega_1)\cap L_{sp}^{p-1}(\mathbb R^n)$}, we obtain $(U-V)^+\in W^{s,p}(\Omega_1)\cap L_{sp}^{p-1}(\mathbb R^n)$.  Therefore, $(U-V)^+\in X^{s, p}_{0}(\Omega_0, \Omega_1)$.

Now we compare $U$ with $V$ by taking $\psi=(U-V)^+$ in \eqref{s5:test}. Subtracting the two  identities obtained from \eqref{s5:test} with $h=U$ and $h=V$ yields
\[
\int_{\mathbb R^n}\int_{\mathbb R^n}
\frac{\bigl(J_U(x,y)-J_V(x,y)\bigr)
\bigl[(U(x)-V(x))^+-(U(y)-V(y))^+\bigr]}{|x-y|^{n+sp}}\,dy\,dx=0.
\]
By \eqref{eq:detailed-comparison-sign}, the integrand is
nonnegative. As $(U-V)^+=0$
{a.e. in} $\mathbb R^n\setminus \Omega_0$, the strictness in
\eqref{eq:detailed-comparison-sign} implies
$U\le V$ almost everywhere in $\mathbb R^n$.
Combining the three comparisons proves \eqref{s5:sandwich}.
\end{proof}

We now prove Theorem~\ref{thm:main} using Lemma~\ref{s5:replacement}.

\begin{proof}[Proof of Theorem~\ref{thm:main}]
Since  $u\le v$ a.e. in $\mathbb R^n$ and $u, v\in C(\Omega)$, we have $u(x)\le v(x)$ for every $x\in\Omega$. Let $x_0\in \Omega$ be the point satisfying $u(x_0)=v(x_0)$. Assume on the contrary that the functions $u$ and $v$ do not coincide almost everywhere in $\mathbb R^n$. By Remark~\ref{s2:sub-super-}, we have 
\begin{equation*}
	(-\Delta_p)^s u\le(-\Delta_p)^s v
	\qquad\text{weakly in }\Omega.
\end{equation*}
Then it follows from Proposition~\ref{thm:general-weak}
that $u<v$ almost everywhere in $\Omega$.
Therefore, we may use the fixed set $E$ and $\delta>0$ from
\eqref{s3:gap-set}, and take $r>0$ as in
\eqref{s3:contact-ball}. Set
\[
 \Omega_0=B_r(x_0)\quad\text{and} \quad
 \Omega_1=B_{2r}(x_0).\]
 Then 
\[
{\Omega_0}\Subset\Omega_1\Subset\Omega \quad\text{and}\quad
 E\subset \mathbb R^n\setminus\Omega_0.
\]

Applying Lemma~\ref{s5:replacement} with $f=0$ in $\Omega$ gives $U\in X^{s, p}_{u}(\Omega_0, \Omega_1)$ and $V\in X^{s, p}_{v}(\Omega_0, \Omega_1)$  with
\begin{equation}\label{s5:u<U}
u\le U\le V\le v\quad\text{almost everywhere in }\mathbb R^n.
\end{equation}
Moreover, for every $\psi\in X^{s, p}_{0}(\Omega_0, \Omega_1)$, 
\begin{equation}\label{s5:test-again}
	\int_{\mathbb R^n}\int_{\mathbb R^n}
	J_h(x,y)
	\frac{\psi(x)-\psi(y)}{|x-y|^{n+sp}}\,dy\,dx
	=0
\end{equation}
holds for $h=U$ and $h=V$.  

Because  $C_0^\infty(\Omega_0)\subset X^{s, p}_{0}(\Omega_0, \Omega_1)$, we obtain from \eqref{s5:test-again}  that both $U$ and $V$ are weak solutions of $(-\Delta_p)^s h=0$ in $\Omega_0$. This, together with  Lemma~\ref{s2:regularity}, yields that both $U$ and $V$ are continuous in $\Omega_0$. By the continuity of $u$, $v$, $U$ and $V$ in $\Omega_0$, the relation \eqref{s5:u<U} implies that 
\[
	u(x)\le U(x)\le V(x)\le v(x)\quad\text{for all } x\in \Omega_0.
\]
Since $u(x_0)=v(x_0)$, we have $U(x_0)=V(x_0)$.

On the other hand, the fact that $E\subset\mathbb R^n\setminus\Omega_0$ implies  $U=u$ and $V=v$ a.e. in $E$. This, together with \eqref{s3:gap-set}, gives that
\[
 V(y)-U(y)=v(y)-u(y)\ge\delta
 \quad\text{for almost every }y\in E.
\]
Thus $U$ and $V$ do not coincide almost everywhere on $\mathbb R^n$.
However, because $U(x_0)=V(x_0)$ and both  $U$ and $V$ are weak solutions of $(-\Delta_p)^s h=0$ in $\Omega_0$, Theorem~\ref{cor:homogeneous-solutions} gives that $U=V$ a.e. in $\mathbb R^n$, which leads to a contradiction.   Therefore, the functions $u$ and $v$  coincide almost everywhere in $\mathbb R^n$.  The continuity of $u$ and $v$ in $\Omega$ yields $u(x)=v(x)$ for all $x\in \Omega$, which completes the proof.
\end{proof}

\section{Applications}\label{sec:applications}
\subsection{Maximum of weak solutions}
We present the proof of Theorem~\ref{thm:finite-maxima}.
\begin{proof}[Proof of Theorem~\ref{thm:finite-maxima}]
We first verify that $U$ satisfies
\begin{equation}\label{s61:verify-U}
	U\in W^{s,p}_{\mathrm{loc}}(\Omega)\cap L_{sp}^{p-1}(\mathbb R^n).
\end{equation}
To this end, we first show
\begin{equation}\label{s6:fun-ine}
|U(x)-U(y)|\leq \max_{1\leq j\leq m} |u_j(x)-u_j(y)|.
\end{equation}
Indeed, let $1\leq j'\leq m$ with $U(x)=u_{j'}(x)$. Then 
\[
U(x)-U(y)= u_{j'}(x)-\max_{1\leq j\leq m}u_j(y)\leq u_{j'}(x)-u_{j'}(y)\leq \max_{1\leq j\leq m} |u_j(x)-u_j(y)|
\]
{Interchanging $x$ and $y$ yields \eqref{s6:fun-ine}.} 

By \eqref{s6:fun-ine}, we have
\[
 |U(x)-U(y)|^p
 \le\max_{1\le j\le m}|u_j(x)-u_j(y)|^p
 \le\sum_{j=1}^m|u_j(x)-u_j(y)|^p.
\]
This implies that for any open set $\Omega'\Subset\Omega$, 
\begin{equation}\label{s61:U-bound}
 [U]_{W^{s,p}(\Omega')}^p
 \le\sum_{j=1}^m[u_j]_{W^{s,p}(\Omega')}^p<\infty.
\end{equation}
Moreover, since 
\begin{equation}\label{eq:s61-U}
|U(x)|\le\max_{1\leq j\leq m}|u_j(x)|\le\sum_{j=1}^m|u_j(x)|,
\end{equation}
we have
$$\|U\|^p_{L^p(\Omega')}\leq \sum_{j=1}^m \|u_j\|^p_{L^p(\Omega')}<\infty.$$ Since $u_j\in L^1_{\mathrm{loc}}(\mathbb R^n)$ for every $j$, it follows from \eqref{eq:s61-U} that $U\in L^1_{\mathrm{loc}}(\mathbb R^n)$. Therefore
$U\in W^{s,p}_{\mathrm{loc}}(\Omega)$.
By \eqref{eq:s61-U} again, we further have
\[
 |U(y)|^{p-1}\le\max_{1\le j\le m}|u_j(y)|^{p-1}
 \le\sum_{j=1}^m|u_j(y)|^{p-1}.
\]
Multiplying by $(1+|y|)^{-n-sp}$ and integrating over $\mathbb R^n$ proves $U\in L_{sp}^{p-1}(\mathbb R^n)$. Thus, we have verified \eqref{s61:verify-U}.

We now prove that the three conditions (i)-(iii) are equivalent. For (i) $\Rightarrow $ (ii), since $\Omega$ is nonempty and open, it is obvious by taking $\Omega_0=\Omega$.

For (ii) $\Rightarrow $ (iii), assume that there is a nonempty open
$\Omega_0\subset\Omega$ such that $U$ is a weak solution of
$(-\Delta_p)^s U=f$ in $\Omega_0$. Note that each $u_j$ is a weak solution of $(-\Delta_p)^s u_j=f$ in $\Omega$, and hence also in $\Omega_0$. By Remark~\ref{s2:sub-super-}, we obtain that for every $1\leq j\leq m$,
$$(-\Delta_p)^s u_j\le(-\Delta_p)^s U \quad \text{weakly in } \Omega_0.$$
By the definition of $U$, we have
\[
\Omega_0\subset\bigcup_{j=1}^m\big\{x\in \Omega_0:u_j(x)=U(x)\big\}.
\]
Since $\Omega_0$ has positive measure and the above is a finite union, there exists at least one index $1\leq j_0\leq m$ such that
 $$\big|\{x\in \Omega_0:u_{j_0}(x)=U(x)\}\big|>0.$$
  Applying  Proposition~\ref{thm:general-weak} with $\Omega=\Omega_0$, $u=u_{j_0}$, and $v=U$ gives $u_{j_0}=U$ almost everywhere in $\mathbb R^n$. This proves the condition (iii).

For (iii) $\Rightarrow $ (i), assume that $U=u_{j_0}$ almost everywhere in $\mathbb R^n$. Since $u_{j_0}$ is a weak solution of $(-\Delta_p)^s u_{j_0}=f$ in $\Omega$, so is $U$. 
\end{proof}


\subsection{A maximum principle for the gradient}
We give the proof of the maximum principle for the gradients of fractional $p$-harmonic functions in Theorem~\ref{thm:gradient-max-scp}.
\begin{proof}[Proof of Theorem~\ref{thm:gradient-max-scp}]

Since $u\in L^\infty(\mathbb R^n)$, it belongs to
$L_{sp}^{p-1}(\mathbb R^n)$. 
Furthermore,  $u\in C^1(\mathbb R^n)$ and $\|\nabla u\|_{L^\infty(\mathbb R^n)}=L$ imply that $u$ is 
$L$-Lipschitz on $\mathbb R^n$, i.e., 
\begin{equation}\label{s62:L-lipschitz}
|u(x)-u(y)|\le L|x-y| \quad \text{for all } x, y\in \mathbb R^n.
\end{equation}
Thus, on any bounded open set $\Omega'\subset\mathbb R^n$, we have
\begin{align*}
 \int_{\Omega'}\int_{\Omega'}
 \frac{|u(x)-u(y)|^p}{|x-y|^{n+sp}}\,dx\,dy
 &\le L^p\int_{\Omega'}\int_{\Omega'} |x-y|^{p-n-sp}\,dx\,dy\\
 &\le L^p \int_{\Omega'}\int_{B(y, \operatorname{diam} \Omega')} |x-y|^{p-n-sp}\,dx\,dy<\infty,
\end{align*}
because $|\Omega'|<\infty$ and $\int_0^{\operatorname{diam} \Omega'} t^{p(1-s)-1}\,dt<\infty$. Hence
$u\in W^{s,p}_{\mathrm{loc}}(\mathbb R^n)$. 

Fix an arbitrary unit vector $e\in\mathbb S^{n-1}$ and $t>0$.
Let 
\begin{equation}\label{eq:app-difference-and-domain}
 w_t(x):=\frac{u(x+te)-u(x)}t,
 \qquad D_t:=\Omega\cap(\Omega-te),
\end{equation}
where $\Omega-te=\{x\in\mathbb R^n:x+te\in\Omega\}$.
Since $\Omega$ is open and bounded,  the set $D_t$ is also open and bounded. The Lipschitz condition \eqref{s62:L-lipschitz} implies
\begin{equation}\label{eq:app-difference-bound}
 |w_t(x)|\le L\quad\text{for every }x\in\mathbb R^n.
\end{equation}
{We claim that}
\begin{equation}\label{eq:app-difference-maximum}
 \sup_{\mathbb R^n}w_t=\sup_{D_t^c}w_t,
\end{equation}
where $D_t^c=\mathbb R^n\setminus D_t$.

To verify this claim, if $D_t=\emptyset$, there is nothing to prove. Suppose that
$D_t\ne\emptyset$. Write
\[
 M_t:=\sup_{\mathbb R^n}w_t
 \quad \text{and} \quad m_t:=\sup_{D_t^c}w_t.
\]
Both $M_t$ and $m_t$ are finite by \eqref{eq:app-difference-bound},
and clearly $m_t\le M_t$. Assume, for a contradiction, that
\begin{equation}\label{eq:app-strict-difference-gap}
 M_t>m_t.
\end{equation}
Choose a sequence $\{x_j\}$ in $\mathbb R^n$ such that
$w_t(x_j)\to M_t$. By \eqref{eq:app-strict-difference-gap},
for all sufficiently large $j$, we have $w_t(x_j)>{m_t}$, and hence $x_j\in D_t$. Since $D_t$ is bounded, $\{x_j\}$ has a subsequence converging to some $x_t\in\overline{D_t}$. By the continuity of $w_t$, we obtain $w_t(x_t)=M_t$. Moreover, since the openness of $D_t$ gives $\partial D_t\subset D_t^c$, we know that $x_t$ does not belong to $\partial D_t$. Indeed, otherwise $x_t\in D_t^c$, which would yield $M_t=w_t(x_t)\le m_t$,  contradicting
\eqref{eq:app-strict-difference-gap}.  Therefore, we have
\begin{equation}\label{eq:app-internal-maximizer}
 x_t\in D_t \quad \text{and} \quad w_t(x_t)=M_t.
\end{equation}

Define
\[
 U_t(x):=u(x+te)\quad\text{and}\quad V_t(x):=u(x)+tM_t.
\]
By the definition of $M_t$, for every $x\in\mathbb R^n$, we have
\[
 U_t(x)-V_t(x)
 =t\bigl(w_t(x)-M_t\bigr)\le0.
\]
{Hence $U_t\le V_t$ in $\mathbb R^n$.} 

Next, we show that both $U_t$ and $V_t$ are weak solutions of $(-\Delta_p)^s h=0$ in $D_t$. Since $u\in W^{s,p}_{\mathrm{loc}}(\mathbb R^n)\cap L_{sp}^{p-1}(\mathbb R^n)$, it is clear that both $U_t$ and $V_t$ belong to $W^{s,p}_{\mathrm{loc}}(\mathbb R^n)\cap L_{sp}^{p-1}(\mathbb R^n)$. Moreover,  for any $\phi\in C_0^\infty(D_t)$, since  both $x$ and $x+te$
belong to $\Omega$ for $x\in D_t$, we have {$\phi(\cdot-te) \in C_0^\infty(\Omega)$}. Because $u$ is a weak solution of $(-\Delta_p)^s u=0$ in $\Omega$, we obtain
\begin{align*}
\int_{\mathbb R^n}\int_{\mathbb R^n}
&\frac{J_{U_t}(x,y)
	(\phi(x)-\phi(y))}{|x-y|^{n+sp}}\,dy\,dx\\
	&=\int_{\mathbb R^n}\int_{\mathbb R^n} \frac{J_{u}(x+te,y+te)(\phi(x)-\phi(y))}{|x-y|^{n+sp}}\,dy\,dx\\
&=\int_{\mathbb R^n}\int_{\mathbb R^n} \frac{J_u(z,\xi)(\phi(z-te)-\phi(\xi-te))}{|z-\xi|^{n+sp}}\,d\xi\,dz=0,
\end{align*}
{where we used the change of variables $z=x+te$ and $\xi=y+te$. This shows that} $U_t$ is a weak solution of $(-\Delta_p)^s U_t=0$  in $D_t$. Similarly, since {$V_t$ differs from $u$ by a constant},  $V_t$ is also a weak solution of $(-\Delta_p)^s V_t=0$  in $D_t$. 

Therefore, all hypotheses of Theorem~\ref{cor:homogeneous-solutions} hold for $U_t$ and $V_t$ on $D_t$. {At the point $x_t$}, it follows from \eqref{eq:app-internal-maximizer} that
\[
U_t(x_t)=u(x_t+te)=u(x_t)+tw_t(x_t)= u(x_t)+tM_t=V_t(x_t).
\]
By the strong comparison principle in Theorem~\ref{cor:homogeneous-solutions}, we have $U_t=V_t$ a.e. in $\mathbb R^n$. The continuity of $U_t$ and $V_t$ on $\mathbb R^n$ yields that $U_t(x)=V_t(x)$ for every $x\in \mathbb R^n$. Consequently, $w_t\equiv M_t$ throughout $\mathbb R^n$, and hence $m_t=M_t$, contradicting  \eqref{eq:app-strict-difference-gap}. {This proves \eqref{eq:app-difference-maximum}.}
\smallskip

We return to the proof. Set
\[
 q_t:=\sup_{N_{2t}(\Omega^c)}\partial_eu,
\]
 where $N_{2t}(\Omega^c)
 :=\{x\in\mathbb R^n:\dist(x,\Omega^c)<2t\}$. Then $q_t$ is finite because $u\in C^1(\mathbb R^n)$ and $\|\nabla u\|_{L^\infty(\mathbb R^n)}=L$.
Let $x\in D_t^c$. Then at least one of $x$ and $x+te$
belongs to $\Omega^c$. Indeed, otherwise both would be in
$\Omega$ and hence $x\in D_t$. If $x\in\Omega^c$,
then for each $\alpha\in[0,t]$,
\[
 \dist(x+\alpha e,\Omega^c)\le|\alpha e|\le t<2t.
\]
If instead $x+te\in\Omega^c$, then
\[
 \dist(x+\alpha e,\Omega^c)\le|(t-\alpha)e|\le t<2t.
\]
Thus the segment $\{x+\alpha e:0\le \alpha\le t\}$ lies
in $N_{2t}(\Omega^c)$. By the fundamental theorem of calculus
along this segment, we have
\[
 w_t(x)
 =\frac1t\bigl(u(x+te)-u(x)\bigr)
   =\frac1t\int_0^t\partial_eu(x+\alpha e)\,d\alpha\le\frac1t\int_0^t q_t\,{d\alpha}=q_t.
\]
Taking the supremum over $D_t^c$ and using
\eqref{eq:app-difference-maximum}, we conclude that
\begin{equation}\label{eq:app-boundary-layer-bound}
 w_t(x)\le\sup_{\mathbb R^n}w_t
 =\sup_{D_t^c}{w_t}\le q_t
 \quad\text{for every }x\in\mathbb R^n.
\end{equation}

Let 
\[
 q:=\sup_{\Omega^c}\partial_eu\quad \text{and}\quad K=\overline{\{x\in \mathbb R^n: \dist(x, \Omega)< 1\}}.
\]
Since $\Omega$ is bounded, the set $K$ is compact. Since $u\in C^1(\mathbb R^n)$,  the
continuous function $\nabla u$ is uniformly continuous
on $K$. Hence there exists a {nonnegative nondecreasing function $g$} such that
\[
 \lim_{r\to0^+}g(r)=0\quad\text{and}\quad |\nabla u(x)-\nabla u(y)|\le g(|x-y|) \quad \text{for all } x, y\in K.
\]

Since
{$\Omega^c\subset N_{2t}(\Omega^c)$, we have $q\le q_t$}. On the other hand, for $0<t<1/2$, 
if $x\in N_{2t}(\Omega^c)\cap\Omega$, choose
$y\in\Omega^c$ with {$|x-y|<2t$}. Then both $x$ and $y$
belong to $K$, and hence
\[
 \partial_eu(x)
 \le\partial_eu(y)+|\nabla u(x)-\nabla u(y)|
 \le q+g(2t).
\]
If $x\in N_{2t}(\Omega^c)\cap\Omega^c$, then simply
$\partial_eu(x)\le q$. Therefore, 
\[
{q\le q_t\le q+g(2t).}
\]
Since $\lim_{r\to0^+}g(r)=0$, we have
\begin{equation}\label{eq:app-neighborhood-limit}
\lim_{t\to0^+}q_t=q.
\end{equation}

Since $u\in C^1(\mathbb R^n)$, for each fixed $x$,
\[
 \lim_{t\to0^+}w_t(x)
 =\lim_{t\to0^+}\frac{u(x+te)-u(x)}t
 =\partial_eu(x).
\]
Letting $t\to0^+$ in
\eqref{eq:app-boundary-layer-bound} and using
\eqref{eq:app-neighborhood-limit} yields
\[
 \partial_eu(x)\le q=\sup_{\Omega^c}\partial_eu
 \quad\text{for every }x\in\mathbb R^n,
\]
which proves \eqref{eq:app-directional-max}. Since
\[
 |\nabla u(x)|
 =\sup_{e\in\mathbb S^{n-1}}e\cdot\nabla u(x)
 =\sup_{e\in\mathbb S^{n-1}}\partial_eu(x),
\]
 {taking the supremum over $e\in \mathbb S^{n-1}$}  of \eqref{eq:app-directional-max} proves \eqref{eq:app-gradient-max}. This completes the proof.
\end{proof}

\subsection{\texorpdfstring{{Affine rigidity of  Lipschitz fractional $p$-harmonic functions}}{Affine rigidity of  Lipschitz fractional $p$-harmonic functions}} 
We present the proof of  Theorem~\ref{thm:extremal-secant-scp}. We first give a lemma showing that if an affine function $u$ {belongs} to $ L_{sp}^{p-1}(\mathbb R^n)$ with $sp\leq p-1$, then $u$ must be a constant function.
\begin{lemma}\label{s63:lemma}
{Let $n\ge1$, $0<s<1$ and $1<p<\infty$. Assume that $u$ is an affine function in $\mathbb R^n$, that is,} 
	$$u(x)=a\cdot x+b\quad \text{for every } x\in \mathbb R^n,$$
	for some $a\in \mathbb R^n$ and $b\in \mathbb R$. If $sp\leq p-1$ and $u\in L_{sp}^{p-1}(\mathbb R^n)$, then $a=0$ and $u$ is  constant.
\end{lemma}
\begin{proof}
	Assume that $a\not=0$, and let
	\[
	\Gamma:=\{\omega\in\mathbb S^{n-1}:
	a\cdot\omega>|a|/2\}.
	\]
{Set $\beta:=\mathcal H^{n-1}(\Gamma)>0$. For $n=1$, the sphere $\mathbb S^0=\{-1,1\}$ consists of two points, and $\Gamma$ contains exactly one of them, so $\beta=1$.}
There exists {$R_0\ge1$} sufficiently large such that 	for all $\omega\in\Gamma$ and all  $r\geq R_0$,  
	\[
	|u(r\omega)|=|r\,a\cdot\omega+b|
	\ge r|a|/2-|b|\ge r|a|/4.
	\]
	Thus, 
	\begin{align*}
		\int_{\mathbb R^n}
		\frac{|u(x)|^{p-1}}{(1+|x|)^{n+sp}}\,dx&\ge \int_{\mathbb R^n\setminus {B(0, R_0)}}\frac{|u(x)|^{p-1}}{(1+|x|)^{n+sp}}\,dx\\
		&\geq \frac{|a|^{p-1}\beta}{4^{p-1}}\int_{R_0}^\infty
		\frac{r^{p-1}r^{n-1}}{(1+r)^{n+sp}}\,dr\\
		&\geq {\frac{|a|^{p-1}\beta}{4^{p-1}2^{n+sp}}}
		\int_{R_0}^\infty r^{p-sp-2}\,dr.
	\end{align*}

If $sp\leq p-1$,	the last integral diverges, and hence $u\notin L_{sp}^{p-1}(\mathbb R^n)$, a contradiction. {Consequently, $a=0$ and hence $u$ is a constant function.}	
\end{proof}

{We are now ready to prove Theorem~\ref{thm:extremal-secant-scp}.}

\begin{proof}[Proof of Theorem~\ref{thm:extremal-secant-scp}]
	The same argument as in the proof of Theorem~\ref{thm:gradient-max-scp} implies $u\in W^{s,p}_{\mathrm{loc}}(\mathbb R^n)\cap L_{sp}^{p-1}(\mathbb R^n)$.
If $L=0$, then $u$ is constant and the conclusion holds
with $a=0$. Henceforth, assume that $L>0$ and set
\[
 d:=|y_0-x_0|>0,
 \qquad e:=\frac{y_0-x_0}{d}\in\mathbb S^{n-1}.
\]
Replacing $u$ by $-u$ if necessary, we may assume that
\begin{equation}\label{s63:L-lip-one}
 u(y_0)-u(x_0)=L|x_0-y_0|=Ld.
\end{equation}

For every $t\in[0,d]$, the Lipschitz property of $u$ gives
\begin{equation}\label{s63:ine-to-eq-1}
u(y_0)-u(x_0+te)\le L|y_0-x_0-te|=L(d-t)
\end{equation}
and
\begin{equation}\label{s63:ine-to-eq-2}
u(x_0+te)-u(x_0)\le L|x_0+te-x_0|=Lt.
\end{equation}
It follows from \eqref{s63:L-lip-one} that
\[
Ld=u(y_0)-u(x_0)\leq u(y_0)-u(x_0+te)+u(x_0+te)-u(x_0)\leq Ld.
\]
Therefore, neither of the inequalities \eqref{s63:ine-to-eq-1} and \eqref{s63:ine-to-eq-2} can be strict. 
In particular,
\begin{equation}\label{eq:app-short-secant}
 {u(x_0+te)-u(x_0)=Lt}
 \qquad\text{for all }0\le t\le d.
\end{equation}

Choose $r>0$ such that $B_r(x_0)\subset\Omega$.
For $ 0<t<\min\{r,d\}$,
both $x_0$ and $x_0+te$ belong to $\Omega$.
Consider the nonempty open set
\[
 D_t:=\Omega\cap(\Omega-te),
\]
where $\Omega-te=\{x\in\mathbb R^n:x+te\in\Omega\}$.
Then {$x_0\in D_t$}. Define
\[
 U_t(x):=u(x+te),\qquad V_t(x):=u(x)+Lt.
\]
By the Lipschitz property of $u$, we have
\[
 U_t(x)-V_t(x)
 =u(x+te)-u(x)-Lt\le0
 \quad \text{for all } x\in\mathbb R^n.
\]
Hence $U_t\le V_t$ in $\mathbb R^n$. {Since both functions are globally Lipschitz, the local Sobolev estimate in the proof of Theorem~\ref{thm:gradient-max-scp} gives $U_t,V_t\in W^{s,p}_{\mathrm{loc}}(\mathbb R^n)$. Moreover, the tail space $L_{sp}^{p-1}(\mathbb R^n)$ is invariant under translations and addition of constants, so $U_t,V_t\in L_{sp}^{p-1}(\mathbb R^n)$.} Since $u$ is a weak solution of $(-\Delta_p)^s u=0$ in $\Omega$, we also have that both $U_t$ and $V_t$ are weak solutions  of $(-\Delta_p)^s h=0$ in $D_t$. Therefore, all hypotheses of Theorem~\ref{cor:homogeneous-solutions} hold for $U_t$ and $V_t$ on $D_t$. At the  point $x_0$, it follows from {\eqref{eq:app-short-secant}} that
\[
 U_t(x_0)=u(x_0+te)=u(x_0)+Lt=V_t(x_0).
\]
Applying Theorem~\ref{cor:homogeneous-solutions} yields
$U_t=V_t$ almost everywhere in $\mathbb R^n$. The continuity of $U_t$ and $V_t$ on $\mathbb R^n$ yields that $U_t(z)=V_t(z)$ for every $z\in \mathbb R^n$. Therefore
\begin{equation}\label{eq:app-global-shift}
 u(z+te)=u(z)+Lt
 \qquad\text{for every }z\in\mathbb R^n.
\end{equation}

We next show that for all $x, y\in \mathbb R^n$, 
\begin{equation}\label{s63:pre-Lip}
	u(y)-u(x)=Le\cdot(y-x).
\end{equation}
By induction, 
\eqref{eq:app-global-shift} implies that for every $z\in\mathbb R^n$ and every  $k\in\mathbb N$,
\begin{equation}\label{eq:app-iterate-shift}
 {u(z+kte)=u(z)+kLt.}
\end{equation}
Let  $x,y\in\mathbb R^n$ be arbitrary. The Lipschitz
 property of $u$ gives
\[
 u(y+kte)-u(x)\le L|y-x+kte|.
\]
Combining this with \eqref{eq:app-iterate-shift} yields
\[
 u(y)-u(x)+kLt\le L|y-x+kte|,
\]
which implies
\begin{equation}\label{eq:app-affine-upper}
 u(y)-u(x)
 \le L\bigl(|y-x+kte|-kt\bigr).
\end{equation}
Set $\eta=kt\in \mathbb R$ and $\xi=y-x\in \mathbb R^n$. Then
\begin{equation}\label{eq:app-asymptotic-norm}
 \begin{aligned}
 |y-x+kte|-kt&=|\eta e+\xi|-\eta
 =\frac{|\eta e+\xi|^2-\eta^2}{|\eta e+\xi|+\eta}\\
 &=\frac{2\eta\,e\cdot\xi+|\xi|^2}{|\eta e+\xi|+\eta}
 \longrightarrow e\cdot\xi
 \quad \text{as } \eta\to+\infty.
 \end{aligned}
\end{equation}
Since $\eta\to +\infty$ as $k\to +\infty$, taking $k\to+\infty$ in \eqref{eq:app-affine-upper} and using 
\eqref{eq:app-asymptotic-norm} implies
\begin{equation}\label{eq:app-affine-half}
 u(y)-u(x)\le Le \cdot \xi =Le\cdot(y-x).
\end{equation}
Since $x,y$ are arbitrary, by interchanging them in
\eqref{eq:app-affine-half}, we further have
\[
 u(y)-u(x)\ge Le\cdot(y-x).
\]
This, together with \eqref{eq:app-affine-half},  proves \eqref{s63:pre-Lip}.

By taking $x=0$ in \eqref{s63:pre-Lip}, we obtain 
$$u(y)=Le\cdot y+u(0).$$
Returning to the original function $u$ if its sign was changed, we obtain \eqref{eq:app-affine-conclusion} with $a=Le$ if the sign was unchanged and $a=-Le$ otherwise, and with $b=u(0)$. In either case, $|a|=L$. 

Moreover, if $sp\leq p-1$, it follows from Lemma~\ref{s63:lemma} that $a=0$ and $u$ is constant. This completes the proof.
\end{proof}

\vspace{1cm}

\noindent\textbf{Declaration of generative AI and AI-assisted technologies in the manuscript preparation process.} During the preparation of this manuscript, the authors used ChatGPT and DeepSeek to assist with language refinement and literature searches, and as discussion aids for certain mathematical ideas. The authors have independently verified all mathematical arguments and written the proofs based on their own understanding. The authors take full responsibility for the content of the manuscript.

\bigskip

\noindent\textbf{Funding.} Jiang Li was partly supported by NSFC under Grant No. 12571081 and No. 12371071, and the Key Project of NSF of Hunan Province under Grant No. 2026JJ30002. Zhuang Wang was partly supported by NSF of Hunan Province under Grant No. 2024JJ6299 and No. 2025QT-101, the Scientific Research Fund of Hunan Provincial Education Department under Project No.
25B0095, and NSFC under Grant No. 12101226.

\begingroup

\endgroup


\begin{thebibliography}{99}

\bibitem{AnoopKumar2023}
T. V. Anoop and K. Ashok Kumar,
Domain variations of the first eigenvalue via a strict
Faber--Krahn type inequality,
\emph{Adv. Differential Equations} \textbf{28} (2023),
537--568.

\bibitem{BianchiBrascoSkZagati2024}
F. Bianchi, L. Brasco, F. Sk, and A. C. Zagati,
A note on the supersolution method for Hardy's inequality,
\emph{Rev. Mat. Complut.} \textbf{37} (2024), 323--340.

\bibitem{ref01}
A. Biswas, S. Roy, and A. Sen,
Strong comparison principle and symmetry results for the fractional
$p$-Laplacian,
arXiv:2606.08559 (2026).

\bibitem{BjornBjornErikssonBiqueZhou2026}
A. Bj\"orn, J. Bj\"orn, S. Eriksson-Bique, and X. Zhou,
Uniqueness and nonuniqueness of $p$-harmonic Green functions on weighted $\mathbb R^n$ and metric spaces,
\emph{J. Differential Equations} \textbf{453} (2026), article 113932.

\bibitem{BjornBjornShanmugalingam2021}
A. Bj\"orn, J. Bj\"orn, and N. Shanmugalingam,
The Liouville theorem for $p$-harmonic functions and
quasiminimizers with finite energy,
\emph{Math. Z.} \textbf{297} (2021), 827--854.

\bibitem{ref03}
L. Brasco, E. Lindgren, and A. Schikorra,
Higher H\"older regularity for the fractional $p$-Laplacian
in the superquadratic case,
\emph{Adv. Math.} \textbf{338} (2018), 782--846.

\bibitem{ChenHu2021}
W. Chen and Y. Hu,
Monotonicity of positive solutions for nonlocal problems in unbounded domains,
\emph{J. Funct. Anal.} \textbf{281} (2021), article 109187.

\bibitem{ChenLi2018}
W. Chen and C. Li,
Maximum principles for the fractional $p$-Laplacian and
symmetry of solutions,
\emph{Adv. Math.} \textbf{335} (2018), 735--758.

\bibitem{ColasuonnoFerrariGervasioQuarteroni2023}
F. Colasuonno, F. Ferrari, P. Gervasio, and A. Quarteroni,
Some evaluations of the fractional $p$-Laplace operator
on radial functions,
\emph{Math. Eng.} \textbf{5} (2023),
no.~1, 1--23.

\bibitem{DaiLiuWang2022}
W. Dai, Z. Liu, and P. Wang,
Monotonicity and symmetry of positive solutions to fractional
$p$-Laplacian equation,
\emph{Commun. Contemp. Math.} \textbf{24} (2022),
article 2150005.

\bibitem{Damascelli1998}
L. Damascelli,
Comparison theorems for some quasilinear degenerate
elliptic operators and applications to symmetry and
monotonicity results,
\emph{Ann. Inst. H. Poincar\'e Anal. Non Lin\'eaire}
\textbf{15} (1998), 493--516.

\bibitem{DamascelliPacella1998}
L. Damascelli and F. Pacella,
Monotonicity and symmetry of solutions of $p$-Laplace
equations, $1<p<2$, via the moving plane method,
\emph{Ann. Scuola Norm. Sup. Pisa Cl. Sci.} (4)
\textbf{26} (1998), 689--707.

\bibitem{ref06}
L. M. Del Pezzo and A. Quaas,
A Hopf's lemma and a strong minimum principle for the fractional
$p$-Laplacian,
\emph{J. Differential Equations} \textbf{263} (2017),
no.~1, 765--778.

\bibitem{ref07}
A. Di Castro, T. Kuusi, and G. Palatucci,
Nonlocal Harnack inequalities,
\emph{J. Funct. Anal.} \textbf{267} (2014),
no.~6, 1807--1836.

\bibitem{ref08}
A. Di Castro, T. Kuusi, and G. Palatucci,
Local behavior of fractional $p$-minimizers,
\emph{Ann. Inst. H. Poincar\'e Anal. Non Lin\'eaire}
\textbf{33} (2016), no.~5, 1279--1299.

\bibitem{DieningKimLeeNowak2025}
L. Diening, K. Kim, H.-S. Lee, and S. Nowak,
Higher differentiability for the fractional $p$-Laplacian,
\emph{Math. Ann.} \textbf{391} (2025), 5631--5693.

\bibitem{DiNezzaPalatucciValdinoci2012}
E. Di Nezza, G. Palatucci, and E. Valdinoci,
Hitchhiker's guide to the fractional Sobolev spaces,
\emph{Bull. Sci. Math.} \textbf{136} (2012), no.~5, 521--573.

\bibitem{FiscellaServadeiValdinoci2015}
A. Fiscella, R. Servadei, and E. Valdinoci,
Density properties for fractional Sobolev spaces,
\emph{Ann. Acad. Sci. Fenn. Math.} \textbf{40} (2015), 235--253.

\bibitem{GarainLindgren2024}
P. Garain and E. Lindgren,
Higher H\"older regularity for the fractional $p$-Laplace equation in the subquadratic case,
\emph{Math. Ann.} \textbf{390} (2024), 5753--5792.

\bibitem{GiacomoniKumarSreenadh2021}
J. Giacomoni, D. Kumar, and K. Sreenadh,
Interior and boundary regularity results for strongly nonhomogeneous
$p,q$-fractional problems,
\emph{Adv. Calc. Var.} \textbf{16} (2023), no.~2, 467--501.

\bibitem{GiacomoniKumarSreenadh2022}
J. Giacomoni, D. Kumar, and K. Sreenadh,
A note on the global regularity results for strongly nonhomogeneous
$p,q$-fractional problems and applications,
\emph{C. R. Math. Acad. Sci. Paris} \textbf{360} (2022),
809--817.

\bibitem{GilbargTrudinger2001}
D. Gilbarg and N. S. Trudinger,
\emph{Elliptic Partial Differential Equations of Second Order},
Classics in Mathematics, Springer-Verlag, Berlin, 2001.

\bibitem{HeinonenKilpelainenMartio2006}
J. Heinonen, T. Kilpel\"ainen, and O. Martio,
\emph{Nonlinear Potential Theory of Degenerate Elliptic Equations},
Dover Publications, Mineola, NY, 2006.


\bibitem{IannizzottoMosconiPapageorgiou2023}
A. Iannizzotto, S. Mosconi, and N. S. Papageorgiou,
On the logistic equation for the fractional $p$-Laplacian,
\emph{Math. Nachr.} \textbf{296} (2023),
no.~4, 1451--1468.

\bibitem{IannizzottoMosconiSquassina2016}
A. Iannizzotto, S. Mosconi, and M. Squassina,
Global H\"older regularity for the fractional $p$-Laplacian,
\emph{Rev. Mat. Iberoam.} \textbf{32} (2016), no.~4, 1353--1392.

\bibitem{IannizzottoMosconiSquassinaNote2016}
A. Iannizzotto, S. Mosconi, and M. Squassina,
A note on global regularity for the weak solutions of
fractional $p$-Laplacian equations,
\emph{Atti Accad. Naz. Lincei Rend. Lincei Mat. Appl.}
\textbf{27} (2016), no.~1, 15--24.

\bibitem{ref13}
S. Jarohs,
Strong comparison principle for the fractional $p$-Laplacian
and applications to starshaped rings,
\emph{Adv. Nonlinear Stud.} \textbf{18} (2018),
no.~4, 691--704.

\bibitem{KorvenpaaKuusiLindgren2019}
J. Korvenp\"a\"a, T. Kuusi, and E. Lindgren,
Equivalence of solutions to fractional $p$-Laplace type equations,
\emph{J. Math. Pures Appl.} \textbf{132} (2019), 1--26.

\bibitem{KorvenpaaKuusiPalatucci2016}
J. Korvenp\"a\"a, T. Kuusi, and G. Palatucci,
A note on fractional supersolutions,
\emph{Electron. J. Differential Equations} \textbf{2016} (2016),
no.~263, 1--9.


\bibitem{KumarBiswas2024}
K. Ashok Kumar and N. Biswas,
Strict monotonicity of the first $q$-eigenvalue of the
fractional $p$-Laplace operator over annuli,
\emph{J. Geom. Anal.} \textbf{34} (2024), article 96.

\bibitem{Leoni2023}
G. Leoni,
\emph{A First Course in Fractional Sobolev Spaces},
Graduate Studies in Mathematics, vol.~229, American Mathematical Society,
Providence, RI, 2023.

\bibitem{LiNguyenWang2020}
Y. Y. Li, L. Nguyen, and B. Wang,
Towards a Liouville theorem for continuous viscosity solutions to fully nonlinear elliptic equations in conformal geometry,
in \emph{Geometric Analysis: In Honor of Gang Tian's 60th Birthday},
Progress in Mathematics, Birkh\"auser, Cham, 2020, 221--244.

\bibitem{LiWang2018}
Y. Y. Li and B. Wang,
Strong comparison principles for some nonlinear degenerate elliptic equations,
\emph{Acta Math. Sci. Ser. B (Engl. Ed.)} \textbf{38} (2018), 1583--1590.

\bibitem{Lindqvist2019}
P. Lindqvist,
\emph{Notes on the Stationary $p$-Laplace Equation},
SpringerBriefs in Mathematics, Springer, Cham, 2019.

\bibitem{Liu2021}
Z. Liu,
Maximum principles and monotonicity of solutions for fractional
$p$-equations in unbounded domains,
\emph{J. Differential Equations} \textbf{270} (2021),
1043--1078.

\bibitem{Manfredi1988}
J. J. Manfredi,
$p$-Harmonic functions in the plane,
\emph{Proc. Amer. Math. Soc.} \textbf{103} (1988), no.~2, 473--479.

\bibitem{MaricondaTreu2002}
C. Mariconda and G. Treu,
Gradient maximum principle for minima,
\emph{J. Optim. Theory Appl.} \textbf{112} (2002), 167--186.

\bibitem{WangLiu2024}
X. Wang and Z. Liu,
Maximum principles and monotonicity of solutions to fractional
$p$-Laplacian operator with the Hardy potential,
\emph{Commun. Pure Appl. Anal.} \textbf{23} (2024),
no.~7, 997--1010.

\bibitem{WuChen2020}
L. Wu and W. Chen,
The sliding methods for the fractional $p$-Laplacian,
\emph{Adv. Math.} \textbf{361} (2020),
article 106933.

\bibitem{ref16}
D. Ye and W. Zhang,
Comparison principles and symmetry for subquadratic fractional
$p$-Laplacian equations,
arXiv:2609.02626 (2026).

\bibitem{Zhang2026Gradient}
C. Zhang,
Gradient H\"older regularity for singular fractional $p$-Laplace equations,
arXiv:2608.16243v3 (2026).

\end{thebibliography}
\end{document}